\documentclass[12pt, reqno]{amsart}
\usepackage{amsmath, amsthm, amscd, amsfonts, amssymb, graphicx, xcolor}
\usepackage[bookmarksnumbered, colorlinks, plainpages]{hyperref}
\usepackage{mathrsfs}
\usepackage{amsmath,amssymb}
\usepackage{tikz}
\usetikzlibrary{arrows.meta, positioning, calc}
\newtheorem{theorem}{Theorem}[section]
\newtheorem{lemma}[theorem]{Lemma}
\newtheorem{prop}[theorem]{Proposition}
\newtheorem{corollary}[theorem]{Corollary}
\theoremstyle{definition}
\newtheorem{definition}[theorem]{Definition}

\theoremstyle{remark}
\newtheorem{remark}[theorem]{Remark}
\numberwithin{equation}{section}

\begin{document}
\setcounter{page}{1}

\centerline{}

\centerline{}

\title[]{On the scattering operator of the Kadomtsev-Petviashvili equation}

\author[]{Federico Ferri}


\begin{abstract}
We give a description of the scattering operator for Hamiltonian dispersive equations and we show that for the KP-2 equation it is the identity. 
\end{abstract} \maketitle

\subsection*{Acknowledgements} The author wishes to thank Nicolas Burq and Herbert Koch for the insightful conversations about this problem.

\section{Introduction}

\subsection*{The equation and its physical origin}

The Kadomtsev--Petviashvili (KP) equations were introduced in 1970
\cite{KP1970} as a model for the propagation of weakly nonlinear, weakly
dispersive long waves traveling predominantly in one direction, subject to
slow modulations in the transverse direction. They arise as a two-dimensional correction to the Korteweg-de Vries equation, obtained by restoring the lowest-order transverse effects that the one-dimensional derivation discards. \\
Depending on the sign of the surface tension one obtains KP-1 (strong surface tension) or KP-2 (weak surface tension); throughout, we are
concerned exclusively with the Cauchy problem associated with the latter, which we write in the form
\[
\begin{cases}
\partial_x(\partial_t u+6u\partial_x u+\partial_x^3u)+3\partial_y^2u=0, \\
u(0,x,y)=u_0(x,y),
\end{cases}
\]
or
\[
\begin{cases}
\partial_t u=-6u\partial_x u-\partial_x^3u-3\partial_x^{-1}\partial_y^2u, \\
u(0,x,y)=u_0(x,y).
\end{cases}
\]
The antiderivative $\partial_x^{-1}$ is understood as the Fourier multiplier with symbol $(i\xi)^{-1}$, that is, 
\[
\partial_x^{-1}f(x,y)=\frac{1}{(2\pi)^2}\int_{\mathbb{R}^2}e^{i(x\xi+y\eta)}\frac{\widehat{f}(\xi,\eta)}{i\xi}\,d\xi\,d\eta.
\]
The nonlocal term is what distinguishes the KP dynamics from that of KdV, and it will be the source of most of the technical difficulties below.

The KP-2 equation enjoys the scaling symmetry
\[
  u_\lambda(t,x,y) = \lambda^{2}\,u(\lambda^{3}t,\lambda x,\lambda^{2}y),
  \qquad \lambda>0,
\]
which fixes the anisotropic homogeneous space $\dot H^{-1/2,0}(\mathbb{R}^2)$, given of course by the norm
\[
|\!|u|\!|_{\dot{H}^{s_1,s_2}}=(\int_{\mathbb{R}^2}|\xi|^{2s_1}|\eta|^{2s_2}|\widehat{u}(\xi,\eta)|^2\,d\xi\,d\eta)^{1/2}.
\]

\subsection*{Well-posedness and scattering for KP-2}
The Cauchy theory for KP-2 is by now well developed. Local solutions
were first constructed by Ukai \cite{Ukai1989}, and the modern low-regularity theory begins with Bourgain's introduction of the Fourier restriction norm method \cite{Bourgain1993}, which gives global well-posedness in $L^2(\mathbb{R}^2)$. \\
Refinements in anisotropic Sobolev spaces were obtained by Takaoka and
Tzvetkov \cite{TakaokaTzvetkov2001}, and the theory was pushed to the
scaling-critical space by Hadac, Herr and Koch \cite{HHK2009,HHK2010erratum}, who proved global well-posedness and scattering for small data in the critical space $\dot H^{-1/2,0}(\mathbb{R}^2)$. \\
For small data, 
\[
|\!|u_0|\!|_{\dot H^{-1/2,0}}<\delta, 
\]
in fact, they proved existence of a global solution 
\[
u\in C(\mathbb{R},\dot H^{-1/2,0}(\mathbb{R}^2)).
\]
Moreover, this global solution scatters, that is, there are $u_\pm\in \dot H^{-1/2,0}(\mathbb{R}^2)$ such that 
\[
|\!|u(t)-W(t)u_\pm|\!|_{\dot H^{-1/2,0}}\to 0\qquad\text{ as }t\to\pm\infty. 
\]
Here $W(t)$ denotes the solution operator for the linear KP-2 equation. We also refer to \cite{Saut1993} for the general KP framework. \\
At the level of small data, the existence of the wave operators 
\[
\Omega_{\pm}:u_\pm\longmapsto u_0
\]
and of the scattering map 
\[
S:u_-\longmapsto u_+
\]
is known. The question addressed in the present work is of a different nature: we want to give a precise description of the scattering operator and to understand what form it has. 

\subsection*{The Hamiltonian formulation and the classical S-matrix}

The KP-2 equation is Hamiltonian. In other words, the quantity 
\[
H(u)=\int_{\mathbb{R}^2}\frac{1}{2}(\partial_x u)^2-u^3-\frac{3}{2}(\partial_x^{-1}(\partial_y u))^2\,dx\,dy
\]
is conserved along the flow of the equation, and there is a change of variables such that, in the new variables, the functional $H$ has the form 
\[
H=H_0+H_3, 
\]
with 
\[
H_0=\int_{X}\omega(k)|a(k)|^2\,dk, 
\]
where $\omega(k)$ is called the dispersion law of the equation and $H_3$ is the interaction term of cubic order. Moreover, in these new coordinates, KP-2 is equivalent to 
\[
i\partial_t a=\frac{\partial H}{\partial \overline{a}}.
\]
The iteration of this Hamiltonian equation allows to give a rather precise description of the scattering operator as a series expansion, whose coefficients only depend on the dispersion law $\omega$ and on the coefficients of the interaction terms present in $H_3$. 

\subsection*{Resonances, additional invariants, and degenerate dispersion laws}

The structure of the classical $S$-matrix is governed by the geometry of the resonance manifolds
\begin{align*}
  \Gamma^{n+1,m}=\{ &(k,k_1,\dots,k_N)\in X^{N+1} ;  k+k_1+\ldots+k_n=k_{n+1}+\ldots+k_{n+m},\\ &  \qquad\ \omega(k)+\omega(k_1)+\ldots+\omega(k_n)=\omega(k_{n+1})+\ldots+\omega(k_{n+m})\},
\end{align*}
on which energy and momentum can be simultaneously exchanged. Zakharov and
Shulman \cite{ZS1980,ZS1988,ZS1991,BSZ1990} discovered a remarkable rigidity
phenomenon in this setting: the existence of one additional analytic (with respect to the field variables) invariant of motion, beyond the trivial ones (mass, momentum, energy), forces the existence of infinitely many. Moreover, if the dispersion law is non-degenerative with respect to every resonance manifold (see Definition below) and the system admits one additional invariant of motion, the classical $S$-matrix trivializes. \\
KP-2 sits exactly at the interface of these two mechanisms. It is integrable in the sense of possessing a Lax pair and an infinite hierarchy of conserved quantities \cite{AblowitzSegur1981,Dickey2003}, and its dispersion law $\omega(\xi,\eta)=\xi^3-3\eta^2/\xi$ is non-degenerative, so that we may formulate the main result of this work. 

\subsection*{Main result}
We may state our main result as follows. 

\begin{theorem}\label{KPmain}
Let $S$ denote the classical scattering operator associated with
the KP-2 equation, 
\[
u_+=S(u_-),
\]
that is, the power series 
\[
S=\mathrm{Id}+\sum_{N\geq 2}R_N
\]
in the asymptotic state described in Section 2.2, where $R_N$ is homogeneous of degree $N$. Then $R_2=R_3=0$. Moreover, under the regularity assumption \textbf{(R)} on the scattering amplitudes introduced in Section 2.2, we have $R_N=0$ for all $N$, that is, $S = \mathrm{Id}$ and the scattering states coincide, 
\[
u_+=u_-.
\]
\end{theorem}
We stress that Theorem \ref{KPmain} is a statement on the classical $S$-matrix in the sense of Zakharov and Shulman, that is, at the level of formal perturbation theory: the convergence of the series, as well as the exchange of the limits $t\to+\infty$, $\varepsilon\to 0^+$ with the summation, are not addressed here. The relation with the scattering map constructed by Hadac, Herr and Koch is discussed in Remark \ref{HHKrmk}. We also point out that the regularity assumption \textbf{(R)} is not a technical one: without it, the argument cannot exclude a nonlinear phase shift of the form $c\mapsto c\,e^{i\Phi(|c|^2)}$, see Remark \ref{elastic}.
The rest of this work is dedicated to the proof of this theorem and is structured as follows. \\
We first fix some notations and we recall some well-known facts on the linear KP-2 equation and its associated initial value problem. \\
The core of the work is Section 2.2, where we describe in detail the general Hamiltonian formalism that Shulman and Zakharov adopt to study the scattering operator of dispersive wave systems in \cite{ZS1988}. The main theorem of this Section is a rigidity result on additional motion invariants and it states that, on each resonance surface, either the corresponding coefficient of the scattering operator vanishes, or the additional constant of motion must satisfy an exchange law of the same form of those of the mass and of the energy. As a corollary, we show that if the dispersion law is non-degenerative, the presence of an additional invariant of motion forces the scattering operator to be simply the identity, provided the scattering amplitudes satisfy the regularity assumption \textbf{(R)}. \\
In the last section, Section 2.3, we focus exclusively on the KP-2 equation and we discuss the non-degeneracy of its dispersion law and the existence of additional constants of motion. Doing that, the proof of Theorem \ref{KPmain} is going to be complete.

\subsection*{Notations for the Linear Equation}
The solution of the linear IVP with initial data $u_0$ satisfies
\[
\widehat{u}(t,\xi,\eta)=e^{it\omega(\xi,\eta)}\,\widehat{u}_0(\xi,\eta), 
\]
with
\[
\omega(\xi,\eta)=\xi^3-3\frac{\eta^2}{\xi}.
\]
The solution is then 
\begin{align*}
u(t,x,y)&=\mathscr{F}^{-1}(e^{it\omega(\xi,\eta)}\,\widehat{u}_0)(x,y) \\
&=\frac{1}{(2\pi)^2}\int_{\mathbb{R}^2}e^{i(x\xi+y\eta+t\omega(\xi,\eta))}\,\widehat{u}_0(\xi,\eta)\,d\xi\,d\eta.
\end{align*}
We denote this operator as 
\[
u(t)=W(t)u_0.
\]

\section{Zakharov Scattering Structure for Hamiltonian Equations}

We review Zakharov and Shulman's theory of scattering for Hamiltonian equations. They consider Hamiltonians with a quadratic part, including the dispersion law of the system and representing the free motion, and a higher order part, representing the interactions and the non linear states. Using an iteration argument, they are able to describe the scattering operator of a Hamiltonian system only in terms of the dispersion law and the coefficients of the interactions. \\
We consider, in this Section, a Hamiltonian system with cubic interaction term, defined over some open set $X\subseteq\mathbb{R}^d$, 
\[
H=H_0+H_3,
\]
with 
\[
H_0=\int_X\omega(k)|a(t,k)|^2\,dk, 
\]
\begin{align*}
    H_3&=\sum_{s_1,s_2,s_3\in\{\pm 1\}}\int_{X^3} V^{(s_1,s_2,s_3)}(k_1,k_2,k_3)\,a^{(s_1)}(t,k_1)a^{(s_2)}(t,k_2)a^{(s_3)}(t,k_3) \\    &\qquad\qquad\qquad\qquad\qquad\delta(s_1k_1+s_2k_2+s_3k_3)\,dk_1\,dk_2\,dk_3,
    \end{align*}
where $a^{(1)}=a$, $a^{(-1)}=\overline{a}$. \\
In general, there would be $2^3=8$ combinations for each triple $(s_1,s_2,s_3)$. However, the coefficients 
\[
V^{(s_1,s_2,s_3)}(k_1,k_2,k_3)
\]
are not completely independent between them, as they must satisfy a set of symmetries. First, $H_3$ is invariant under the action of any permutation of the couples $(s_j,k_j)$, therefore we have a \textbf{permutation symmetry}: 
\[
V^{(s_1,s_2,s_3)}(k_1,k_2,k_3)=V^{(s_2,s_1,s_3)}(k_2,k_1,k_3)=V^{(s_1,s_3,s_2)}(k_1,k_3,k_2).
\]
Basically, what matters is only the quantity of negative signs in each term, therefore the only relevant combinations are 
\[
(1,1,1), \quad (-1,1,1), \quad (-1,-1,1), \quad (-1,-1,-1),
\]
so the choices are reduced from 8 to 4. \\
Moreover, the Hamiltonian must be real, so there is a further symmetry to impose, that is, 
\[
\overline{V^{(-s_1,-s_2,-s_3)}(k_1,k_2,k_3)}=V^{(s_1,s_2,s_3)}(k_1,k_2,k_3),
\]
which is compatible with the fact that 
\[
\overline{a^{(s)}}=a^{(-s)}.
\]
Therefore, we only have the triples 
\[
(1,1,1) \quad\text{ and }\quad (1,1,-1),
\]
as the other two can be obtained by flipping the signs. \\
We consider, to guarantee existence of solutions, the adiabatic Hamiltonian 
\[
H^\varepsilon=H_0+e^{-\varepsilon|t|}H_3
\]
and we introduce the interaction variables 
\[
a^{(s)}(t,k)=b^{(s)}(t,k)e^{-ist\omega(k)}, \quad s=\pm 1.
\]
We can see that if the state $a$ satisfies the Hamilton equation
\[
i\partial_t a=\frac{\partial H^\varepsilon}{\partial \overline{a}}, 
\]
then
\[
is\partial_t b^{(s)}=e^{-\varepsilon|t|}\frac{\partial \widetilde{H}_3}{\partial b^{(-s)}},
\]
where $\widetilde{H}_3$ is the interaction Hamiltonian expressed with respect to the variables $b$ instead of $a$. 

We used the following definition of functional derivative.
\begin{definition}
    Let $H$ be a functional defined on some function space over $X$, and let $f$ be an element of that space. The derivative 
    \[
    \frac{\partial H}{\partial f}
    \]
    is defined as the function satisfying 
    \[
    \frac{d}{dt}H(f+tg)|_{t=0}=2\,\mathrm{Re}\int_X\frac{\partial H}{\partial f}(k)\overline{g(k)}\,dk
    \]
    for any test direction $g$. 
\end{definition}
With this definition, it is straightforward to see that 
\[
\frac{\partial H_0}{\partial\overline{a}}(k)=\omega(k)a(k),
\]
\begin{align*}
    \frac{\partial H_3}{\partial\overline{a}}(k)&=3\sum_{s_1,s_2}\int_{X^2}V^{(-1,s_1,s_2)}(k,k_1,k_2)a^{(s_1)}(t,k_1)a^{(s_2)}(t,k_2) \\
    &\qquad\qquad\qquad\delta(-k+s_1k_1+s_2k_2)\,dk_1\,dk_2,
\end{align*}
where the factor $3$ comes from the three possible positions of the derivative, by the permutation symmetry. To lighten the notation, from now on we absorb this factor into the coefficients, that is, we write $V$ instead of $3V$. More generally, we have 
\[
\frac{\partial H_3}{\partial a^{(-s)}}(k)=\sum_{s_1,s_2}\int_{X^2}V^{(-s,s_1,s_2)}(k,k_1,k_2)a^{(s_1)}(t,k_1)a^{(s_2)}(t,k_2)\delta(-sk+s_1k_1+s_2k_2)\,dk_1\,dk_2.
\]
Moreover, 
\begin{align*}
    is\partial_t b^{(s)}&=ise^{ist\omega(k)}\partial_t a^{(s)}-e^{ist\omega(k)}\omega(k)a^{(s)} \\
    &=e^{ist\omega(k)}\frac{\partial H^\varepsilon}{\partial a^{(-s)}}-e^{ist\omega(k)}\omega(k)a^{(s)} \\
    &=e^{ist\omega(k)}e^{-\varepsilon|t|}\frac{\partial H_3}{\partial a^{(-s)}} \\
    &=e^{-\varepsilon|t|}\frac{\partial\widetilde{H}_3}{\partial b^{(-s)}}.
\end{align*}

It is convenient to rewrite this dynamics as a fixed point formulation, 
\[
b^{(s)}(t,k)=(c^-)^{(s)}(k)-is\int_{-\infty}^t e^{-\varepsilon|t_1|}\frac{\partial \widetilde{H}_3}{\partial b^{(-s)}}(t_1,k)\,dt_1.
\]
Iterating this equation, we obtain a map $c^-(k)\longmapsto b(t,k)$,
\[
b(t,k)=S_\varepsilon(t)(c^-(k)).
\]
As $t\to+\infty$ and $\varepsilon\to0^+$, we have 
\[
c^+(k)=S(c^-(k)).
\]
with the map $S$ that is the scattering operator. The order in which the limits are taken is very important. \\
The dependence of $b^{(s)}$ on $\varepsilon$ is not explicit as the notation is already sufficiently heavy. However, $a^{(s)}$ is the solution of the Hamilton equation with Hamiltonian $H^\varepsilon$, and $b^{(s)}$ is just a phase shift of $a^{(s)}$, so of course it will depend on $\varepsilon$. \\

In our case, we have 
\begin{align*}
\frac{\partial \widetilde{H}_3}{\partial b^{(-s)}}(t,k)&=\sum_{s_1,s_2\in\{\pm 1\}}\int_{X^2} V^{(-s,s_1,s_2)}(k,k_1,k_2)b^{(s_1)}(t,k_1)b^{(s_2)}(t,k_2) \\
&\qquad\qquad e^{-it(-s\omega(k)+s_1\omega(k_1)+s_2\omega(k_2))}\delta(-sk+s_1k_1+s_2k_2)\,dk_1\,dk_2,
\end{align*}
and so the fixed point equation becomes 
\begin{align*}
b^{(s)}(t,k)&=(c^-)^{(s)}(k)-is\sum_{s_1,s_2\in\{\pm 1\}}\int_{-\infty}^t\int_{X^2} V^{(-s,s_1,s_2)}(k,k_1,k_2)b^{(s_1)}(t_1,k_1)b^{(s_2)}(t_1,k_2) \\
&\qquad\qquad\qquad e^{-\varepsilon|t_1|-it_1(-s\omega(k)+s_1\omega(k_1)+s_2\omega(k_2))}\delta(-sk+s_1k_1+s_2k_2)\,dk_1\,dk_2\,dt_1 \\
&=(c^-)^{(s)}(k)+N_\varepsilon(t)(b,b).
\end{align*}

We wrote, informally, $N_\varepsilon(t)(b,b)$ to highlight the fact that the fixed point operator is bilinear with respect to the field variables $b$, therefore, plugging again $b$ into the integral expression we obtain an iteration of the form 
\begin{align*}
    b&=c^-+N_\varepsilon(t)(b,b)=c^-+N_\varepsilon(t)(c^-+N_\varepsilon(t)(b,b),c^-+N_\varepsilon(t)(b,b)) \\
    &=c^-+N_\varepsilon(t)(c^-,c^-)+N_\varepsilon(t)(c^-,N_\varepsilon(t)(b,b))+N_\varepsilon(t)(N_\varepsilon(t)(b,b),c^-)+\ldots
\end{align*}

In other words, we have an expansion 
\[
b^{(s)}(t,k)=\sum_{j\geq 0}(p^{(j)})_\varepsilon^{(s)}(t,k),
\]
which is given by
\begin{align*}
    p^{(0)}&=c^-, \\
    p^{(1)}&=N_\varepsilon(t)(c^-,c^-), \\
    p^{(2)}&=N_\varepsilon(t)(p^{(1)},c^-)+N_\varepsilon(t)(c^-,p^{(1)}), \\
    p^{(3)}&=N_\varepsilon(t)(p^{(2)},c^-)+N_\varepsilon(t)(p^{(1)},p^{(1)})+N_\varepsilon(t)(c^-,p^{(2)}), \\
    &\ldots
\end{align*}
which formally sums to $b=b(t,k)$ and that, as $t\to+\infty$ and $\varepsilon\to 0^+$, gives the scattering operator. We do not address here the convergence of this series: as in \cite{ZS1988}, the scattering operator is understood as the formal power series in $c^-$ obtained in this way, whose term of degree $j+1$ is given by the limit of $p^{(j)}$. \\
For a cubic Hamiltonian, like the one that we are considering, the first steps of the iteration are

\begin{align*}
    (p^{(0)})_\varepsilon^{(s)}(t,k)&=(c^-)^{(s)}(k), \\
    (p^{(1)})_\varepsilon^{(s)}(t,k)&=-is\sum_{s_1,s_2\in\{\pm 1\}}\int_{X^2} V^{(-s,s_1,s_2)}(k,k_1,k_2)(c^-)^{(s_1)}(k_1)(c^-)^{(s_2)}(k_2) \\
    &\qquad\qquad\delta(-sk+s_1k_1+s_2k_2)\int_{-\infty}^t e^{-\varepsilon|t_1|-it_1(-s\omega(k)+s_1\omega(k_1)+s_2\omega(k_2))}dt_1\,dk_1\,dk_2, \\
    (p^{(2)})_\varepsilon^{(s)}(t,k)&=-2\sum_{s_j\in\{\pm 1\}}s\,s_1\int_{X^4} V^{(-s,s_1,s_2)}(k,k_1,k_2)V^{(-s_1,s_3,s_4)}(k_1,k_3,k_4) \\&\qquad\qquad\qquad(c^-)^{(s_2)}(k_2)(c^-)^{(s_3)}(k_3)(c^-)^{(s_4)}(k_4) \\
    &\qquad\qquad\qquad \delta(-sk+s_1k_1+s_2k_2)\delta(-s_1k_1+s_3k_3+s_4k_4) \\
    &\int_{-\infty}^t e^{-\varepsilon|t_1|-it_1(-s\omega(k)+s_1\omega(k_1)+s_2\omega(k_2))}\int_{-\infty}^{t_1} e^{-\varepsilon|t_2|-it_2(-s_1\omega(k_1)+s_3\omega(k_3)+s_4\omega(k_4))}\,dt_2\,dt_1\,dk_j
\end{align*}

As mentioned in \cite{ZS1988}, for any inner time integral we can perform the substitution 
\[
e^{-\varepsilon|t_j|}\longmapsto e^{\varepsilon t_j}, \qquad j\geq 2.
\]
The limit is unchanged and the integration can be carried out explicitly. \\
We give the proof of this fact in the appendix. \\
After we make this substitution, the explicit integration of the inner time integrals becomes easier and we obtain a closed expression for $(p^{(j)})_\varepsilon^{(s)}(t,k)$ and, consequently, for 
\[
\lim_{\varepsilon\to 0^+}\lim_{t\to+\infty}(p^{(j)})_\varepsilon^{(s)}(t,k).
\]
For $j=1,2$, this expression is 
\begin{align*}
    (p^{(1)})^{(s)}(k)&=-2is\pi\sum_{s_1,s_2\in\{\pm 1\}}\int_{X^2} V^{(-s,s_1,s_2)}(k,k_1,k_2)(c^-)^{(s_1)}(k_1)(c^-)^{(s_2)}(k_2) \\
    &\qquad\qquad\delta(-sk+s_1k_1+s_2k_2)\delta(-s\omega(k)+s_1\omega(k_1)+s_2\omega(k_2))\,dk_1\,dk_2,
\end{align*}
\begin{align*}
(p^{(2)})^{(s)}(k)&=-4\pi\sum_{s_j\in\{\pm 1\}}\int_{X^4}\frac{V^{(-s,s_1,s_2)}(k,k_1,k_2)V^{(-s_1,s_3,s_4)}(k_1,k_3,k_4)}{-i(-s_1\omega(k_1)+s_3\omega(k_3)+s_4\omega(k_4)+i0)} \\
&\qquad\qquad\qquad s\,s_1\,(c^-)^{(s_2)}(k_2)(c^-)^{(s_3)}(k_3)(c^-)^{(s_4)}(k_4) \\
&\qquad\qquad\qquad\delta(-sk+s_1k_1+s_2k_2)\delta(-s_1k_1+s_3k_3+s_4k_4) \\
&\qquad\qquad\qquad\delta(-s\omega(k)+s_2\omega(k_2)+s_3\omega(k_3)+s_4\omega(k_4))\,dk_j \\
&=-4\pi\sum_{s_j\in\{\pm 1\}}\int_{X^3}\frac{V^{(-s,s_1,s_2)}(k,k_1,k_2)V^{(-s_1,s_3,s_4)}(k_1,k_3,k_4)}{-i(-s_1\omega(k_1)+s_3\omega(k_3)+s_4\omega(k_4)+i0)}|_{k_1=s_1(sk-s_2k_2)} \\
&\qquad\qquad\qquad s\,s_1\,(c^-)^{(s_2)}(k_2)(c^-)^{(s_3)}(k_3)(c^-)^{(s_4)}(k_4) \\
&\qquad\qquad\qquad\delta(-sk+s_2k_2+s_3k_3+s_4k_4) \\
&\qquad\qquad\qquad\delta(-s\omega(k)+s_2\omega(k_2)+s_3\omega(k_3)+s_4\omega(k_4))\,dk_2\,dk_3\,dk_4
\end{align*}
Here the factor $2s\,s_1$ comes from the product $(-is)(-is_1)$ of the factors in the two iterations and from the fact that, by symmetry, $N_\varepsilon(t)(p^{(1)},c^-)=N_\varepsilon(t)(c^-,p^{(1)})$. The passages that bring to this expression are given in the appendix. \\
Following \cite{ZS1988}, the same structure is obtained for the higher order terms; we stress, however, that in this work the substitution of the inner time integrals is only proved for $j=2$ (Appendix A), and that the proof of Theorem \ref{mainth} below does not rely on the explicit form of the higher order terms, but only on the structural properties \textbf{(S1)}-\textbf{(S3)} below. \\
The result is that, at each order, the scattering operator's terms have the form 
\begin{align*}
\sum_{s_j\in\{\pm 1\}}\int W_N^{(s,s_1,\ldots,s_N)}(c^-)^{(s_1)}\ldots(c^-)^{(s_N)}\delta(-sk+s_1k_1+\ldots+s_Nk_N) \\\delta(-s\omega(k)+s_1\omega(k_1)+\ldots+s_N\omega(k_N))\,dk_j,
\end{align*}
therefore to each choice of the signs $(s,s_1,\ldots,s_N)$, there corresponds a manifold given by the equations 
\[
\Gamma^{n+1,m}:\,
\begin{cases}
    k+k_1+\ldots+k_n=k_{n+1}+\ldots+k_{n+m}, \\    \omega(k)+\omega(k_1)+\ldots+\omega(k_n)=\omega(k_{n+1})+\ldots+\omega(k_{n+m}), \\
    n+m=N.
\end{cases}
\]
We shall call these entities the resonance manifolds and they are exactly the manifolds where, at each order, the terms of the scattering operator have their singularities. \\
The coefficients $W_N$ have their singularities on "younger", lower dimensional resonance manifolds, given by the denominators. In general, however, they are distributions on $\Gamma^{n+1,m}$ and not necessarily locally integrable functions: as we shall see, this point is crucial, and it is the content of the regularity assumption \textbf{(R)} below.

\begin{remark}
A trivial observation is that the scattering map is of the form 
\[
S=1+R,
\]
where $R$ is the nonlinear part of the operator. In other words, we can write 
\[
c^+=c^-+R(c^-),
\]
where $R$ is given, in the limit for $t\to+\infty$ and $\varepsilon\to 0^+$, by the series 
\[
\sum_{j\geq 1}(p^{(j)})_\varepsilon^{(s)}(t,k).
\]
\end{remark}

We shall use the following structural properties of the classical scattering matrix. They hold for the scattering map of a Hamiltonian system, and, at the level of formal power series, for the map obtained by the iteration above; in this work, we take them for granted at this formal level. 
\begin{enumerate}
    \item [\textbf{(S1)}] $S$ commutes with the free flow, that is, $S(e^{-it\omega}c)=e^{-it\omega}S(c)$ for all $t\in\mathbb{R}$. In fact, $S=\Omega_+^{-1}\Omega_-$, and the wave operators intertwine the free and the nonlinear flows. Moreover, the kernels of the homogeneous terms $R_N$ contain the factor $\delta(-sk+s_1k_1+\ldots+s_Nk_N)$, by construction.
    \item [\textbf{(S2)}] $S$ is a symplectic (canonical) transformation, as a limit of compositions of Hamiltonian flows.
    \item [\textbf{(S3)}] If $F=F_0+F_{int}$ is a constant of motion, with 
    \[
    F_0=\int_X f(k)|a(t,k)|^2\,dk
    \]
    and $F_{int}$ of degree at least $3$, then $F_0(S(c))=F_0(c)$. In fact, $F$ is conserved along the Hamiltonian flow, and $F_{int}(a(t))\to 0$ as $t\to\pm\infty$ by dispersion, while $F_0(a(t))=F_0(b(t))\to F_0(c^\pm)$.
\end{enumerate}
We stress that \textbf{(S3)} involves only the quadratic part of $F$: the interaction part vanishes asymptotically and gives no contribution. 

\begin{remark}\label{symplrmk}
    We want to use the structure of the scattering operator as 
    \[
    S=1+R 
    \]
    to give additional symmetries on the scattering amplitudes $W_N$. Let $N\geq 2$ and assume that $R_j=0$ for $2\leq j<N$, so that 
    \[
    S=1+R_N+O(|c|^{N+1}).
    \]
    By \textbf{(S2)}, the differential of $S$ is symplectic; at order $N-1$, this means that the differential of $R_N$ is an infinitesimally symplectic map, that is, $R_N$ is a Hamiltonian vector field: 
    \[
    R_N=-i\frac{\partial T_N}{\partial\overline{c}}
    \]
    for a real homogeneous polynomial $T_N$ of degree $N+1$, 
    \begin{align*}
    T_N(c)=\sum_{p+q=N+1}\int &T^{p,q}(k_1,\ldots,k_p;l_1,\ldots,l_q)\,\overline{c(k_1)}\ldots\overline{c(k_p)}\,c(l_1)\ldots c(l_q) \\
    &\qquad\delta(\sum_{i=1}^pk_i-\sum_{j=1}^ql_j)\,dk\,dl,
    \end{align*}
    where the kernels $T^{p,q}$ are symmetric in the variables $k_i$ and in the variables $l_j$, and the reality of $T_N$ gives 
    \[
    T^{q,p}(l_1,\ldots,l_q;k_1,\ldots,k_p)=\overline{T^{p,q}(k_1,\ldots,k_p;l_1,\ldots,l_q)}.
    \]
    Comparing with the structure of the scattering operator, we have $W^{n+1,m}=-i(n+1)T^{n+1,m}$, and consequently 
    \[
    W^{m,n+1}=-\frac{m}{n+1}\overline{W^{n+1,m}}.
    \]
    We remark that this relation cannot be obtained from the time reversal symmetry alone. In fact, if we consider the conjugated Hamiltonian $H^*=H_0+H_3^*$, obtained by replacing $V^{(s_1,s_2,s_3)}$ with $\overline{V^{(s_1,s_2,s_3)}}$, and the reverse-conjugate states $\alpha(t,k)=\overline{a(-t,k)}$, which solve the Hamilton equation with Hamiltonian $H^*$ and have asymptotic states $\overline{c^{\mp}}$ at $\pm\infty$, we only obtain the identity 
    \[
    S_{H^*}=\mathcal{C}\,S_H^{-1}\,\mathcal{C},
    \]
    where $\mathcal{C}$ denotes the complex conjugation. The scattering operator $S_{H^*}$ is not obtained from $S_H$ simply by conjugating the coefficients, since the explicit factors $i$ and the prescriptions $+i0$ in the iteration are not conjugated when passing from $H$ to $H^*$ (otherwise, we would get $S_H\circ S_H=\mathrm{Id}$, which is false, for instance, for a phase shift).
\end{remark}

\newpage

\tikzset{
  vertex/.style={circle, fill=black, minimum size=5pt, inner sep=0pt},
  leaf/.style={circle, draw=black, fill=white, minimum size=5pt, inner sep=0pt, line width=0.8pt},
  extline/.style={-{Stealth[length=7pt]}, thick},
  intline/.style={thick},
  momlabel/.style={font=\scriptsize},
  timelabel/.style={font=\scriptsize},
}

\begin{remark}
The iteration gives place to a graph structure of the following form:
\begin{tikzpicture}

\begin{scope}[shift={(0,4.3)}]
  \node[font=\bfseries] at (0,3.2) {(a) $p^{(1)}$};

  \node[vertex] (v1) at (0,0.8) {};
  \draw[extline] (v1) -- ++(0,1.2) node[above, font=\scriptsize] {$(k,s)$ at $t$};
  \node[timelabel] at ($(v1)+(0.45,0)$) {$t_1$};

  \draw[intline] (v1) -- ++(-1.3,-1.5) coordinate (l1);
  \draw[intline] (v1) -- ++(1.3,-1.5)  coordinate (l2);
  \node[leaf] at (l1) {};
  \node[leaf] at (l2) {};
  \node[momlabel] at ($(l1)+(0,-0.35)$) {$(k_1,s_1)$};
  \node[momlabel] at ($(l2)+(0,-0.35)$) {$(k_2,s_2)$};

  \node[font=\scriptsize, align=center] at (0,-2.5)
    {$p^{(1)} = N(c^-,c^-)$};
\end{scope}

\begin{scope}[shift={(7.8,4.3)}]
  \node[font=\bfseries] at (0,3.2) {(b) $p^{(2)}$};

  \node[vertex] (v1) at (0,0.8) {};
  \draw[extline] (v1) -- ++(0,1.2) node[above, font=\scriptsize] {$(k,s)$ at $t$};
  \node[timelabel] at ($(v1)+(0.45,0)$) {$t_1$};

  \draw[intline] (v1) -- ++(1.5,-1.1) coordinate (leafA);
  \node[leaf] at (leafA) {};
  \node[momlabel] at ($(leafA)+(0,-0.35)$) {$(k_2,s_2)$};

  \draw[intline] (v1) -- ++(-1.3,-1.4) coordinate (v2pos);
  \node[vertex] (v2) at (v2pos) {};
  \node[timelabel] at ($(v2)+(-0.65,0)$) {$t_2\le t_1$};

  \draw[intline] (v2) -- ++(-1.2,-1.3) coordinate (leafB);
  \draw[intline] (v2) -- ++(0.5,-1.5) coordinate (leafC);
  \node[leaf] at (leafB) {};
  \node[leaf] at (leafC) {};
  \node[momlabel] at ($(leafB)+(0,-0.35)$) {$(k_3,s_3)$};
  \node[momlabel] at ($(leafC)+(0,-0.35)$) {$(k_4,s_4)$};

  \node[font=\scriptsize, align=center] at (0,-3.5)
    {$p^{(2)}=N(N(c^-,c^-),c^-)$};
\end{scope}

\begin{scope}[shift={(0,-3.4)}]
  \node[font=\bfseries] at (0,3.2) {(c) $p^{(3)}$ chain};

  \begin{scope}[shift={(0,-2.0)}]
  \node[vertex] (v1) at (0,2.3) {};
  \draw[extline] (v1) -- ++(0,1.2) node[above, font=\scriptsize] {$(k,s)$ at $t$};
  \node[timelabel] at ($(v1)+(0.45,0)$) {$t_1$};
  \draw[intline] (v1) -- ++(1.6,-1.0) coordinate (leafA);
  \node[leaf] at (leafA) {};
  \node[momlabel] at ($(leafA)+(0,-0.35)$) {$(k_2,s_2)$};

  \draw[intline] (v1) -- ++(-1.2,-1.2) coordinate (v2pos);
  \node[vertex] (v2) at (v2pos) {};
  \node[timelabel] at ($(v2)+(0.85,0)$) {$t_2\le t_1$};
  \draw[intline] (v2) -- ++(1.4,-1.0) coordinate (leafB);
  \node[leaf] at (leafB) {};
  \node[momlabel] at ($(leafB)+(0,-0.35)$) {$(k_4,s_4)$};

  \draw[intline] (v2) -- ++(-1.2,-1.2) coordinate (v3pos);
  \node[vertex] (v3) at (v3pos) {};
  \node[timelabel] at ($(v3)+(0.85,0)$) {$t_3\le t_2$};
  \draw[intline] (v3) -- ++(-0.9,-1.2) coordinate (leafC);
  \draw[intline] (v3) -- ++(0.9,-1.2) coordinate (leafD);
  \node[leaf] at (leafC) {};
  \node[leaf] at (leafD) {};
  \node[momlabel] at ($(leafC)+(0,-0.35)$) {$(k_5,s_5)$};
  \node[momlabel] at ($(leafD)+(0,-0.35)$) {$(k_6,s_6)$};
  \end{scope}

  \node[font=\scriptsize, align=center] at (0,-5.3)
    {$N(N(N(c^-,c^-),c^-),c^-)$};
\end{scope}

\begin{scope}[shift={(7.8,-3.4)}]
  \node[font=\bfseries] at (0,3.2) {(d) $p^{(3)}$ balanced};

  \begin{scope}[shift={(0,-2.0)}]
  \node[vertex] (v1) at (0,2.3) {};
  \draw[extline] (v1) -- ++(0,1.2) node[above, font=\scriptsize] {$(k,s)$ at $t$};
  \node[timelabel] at ($(v1)+(0.45,0)$) {$t_1$};

  \draw[intline] (v1) -- ++(-1.6,-1.2) coordinate (v2pos);
  \draw[intline] (v1) -- ++(1.6,-1.2)  coordinate (v3pos);
  \node[vertex] (v2) at (v2pos) {};
  \node[vertex] (v3) at (v3pos) {};
  \node[timelabel] at ($(v2)+(-0.9,0)$) {$t_2\le t_1$};
  \node[timelabel] at ($(v3)+(0.9,0)$)  {$t_3\le t_1$};

  \draw[intline] (v2) -- ++(-0.9,-1.3) coordinate (leafA);
  \draw[intline] (v2) -- ++(0.75,-1.35) coordinate (leafB);
  \node[leaf] at (leafA) {};
  \node[leaf] at (leafB) {};
  \node[momlabel] at ($(leafA)+(0,-0.35)$) {$(k_3,s_3)$};
  \node[momlabel] at ($(leafB)+(0,-0.35)$) {$(k_4,s_4)$};

  \draw[intline] (v3) -- ++(-0.75,-1.35) coordinate (leafC);
  \draw[intline] (v3) -- ++(0.9,-1.3) coordinate (leafD);
  \node[leaf] at (leafC) {};
  \node[leaf] at (leafD) {};
  \node[momlabel] at ($(leafC)+(0,-0.35)$) {$(k_5,s_5)$};
  \node[momlabel] at ($(leafD)+(0,-0.35)$) {$(k_6,s_6)$};
  \end{scope}

  \node[font=\scriptsize, align=center] at (0,-5.3)
    {$N(N(c^-,c^-),N(c^-,c^-))$};
\end{scope}

\end{tikzpicture}
As we can see, in the final expression of $p^{(j)}(k)$, it is only the leaf variables that contribute to define the surfaces where the terms of the scattering map have their singularities. 
\end{remark}

\begin{remark}
    The multiplication of Dirac delta's needs to be interpreted very carefully in view of H\"ormander's criterion, according to which the product of two distributions $u$ and $v$ is well defined if there is no point $(x,\xi)\in T^*X$ such that 
    \[
    (x,\xi)\in W\!F(u)\qquad\text{ and }\qquad (x,-\xi)\in W\!F(v).
    \]
    In this Remark, $N$ denotes the \textit{total} number of momenta involved (with the notation of $\Gamma^{n+1,m}$, this is $n+m+1$). In our case, 
    \begin{align*}
    W\!F&(\delta(\sum_{j=1}^Ns_jk_j))=\{((k_1,\ldots,k_N);(s_1\lambda,\ldots,s_N\lambda))\in T^*X^N\ ;\ \sum_{j=1}^Ns_jk_j=0, \lambda\in\mathbb{R}^d\setminus\{0\}\}, \\
    W\!F&(\delta(\sum_{j=1}^Ns_j\omega(k_j)))=\{((k_1,\ldots,k_N);\mu(s_1\nabla\omega(k_1),\ldots,s_N\nabla\omega(k_N)))\in T^*X^N\ ; \\
    &\qquad\qquad\qquad\qquad\qquad\sum_{j=1}^Ns_j\omega(k_j)=0, \mu\in\mathbb{R}\setminus\{0\}\}.
    \end{align*}
    At a point $(k_1,\ldots,k_N)$ belonging to the intersection of the singular supports, 
    \[
    \Gamma=\{(k_1,\ldots,k_N)\in X^N\,;\,\sum_{j=1}^Ns_jk_j=0, \ \sum_{j=1}^Ns_j\omega(k_j)=0\},
    \]
    H\"ormander's condition is verified unless
    \[
    s_j\lambda+s_j\mu\nabla\omega(k_j)=0 \qquad\text{ for each }1\leq j\leq N,
    \]
    that is, 
    \[
    \nabla\omega(k_j)=-\frac{\lambda}{\mu} \qquad\text{ for each }1\leq j\leq N,
    \]
    which means that H\"ormander's criterion may fail if 
    \[
    \nabla\omega(k_1)=\ldots=\nabla\omega(k_N). 
    \]
    We thus define the set 
    \[
    C=\{(k_1,\ldots,k_N)\in \Gamma\,;\,\nabla\omega(k_1)=\ldots=\nabla\omega(k_N)\}\subseteq \Gamma
    \]
    and we try to understand how the multiplications of the two delta's is defined. \\
    If $(k_1,\ldots,k_N)\in \Gamma\setminus C$, then the product of delta's is known to be 
    \[    \delta(\sum_{j=1}^Ns_jk_j)\delta(\sum_{j=1}^Ns_j\omega(k_j))\in\mathscr{D}'(X^N\setminus C), 
    \]
    and it is given by the Leray measure on $\Gamma\setminus C$,
    \[    \delta(\sum_{j=1}^Ns_jk_j)\delta(\sum_{j=1}^Ns_j\omega(k_j))=\frac{d\mathscr{H}^{dN-d-1}_\Gamma}{\sqrt{\det{\mathscr{G}}}},
    \]
    where 
    \[
    \mathscr{G}_{jk}=\langle \nabla\alpha_j,\nabla\alpha_k\rangle, \qquad \alpha(k_1,\ldots,k_N)=(\sum_{j=1}^Ns_jk_j,\sum_{j=1}^Ns_j\omega(k_j)),\quad\alpha:X^N\to\mathbb{R}^{d+1}.
    \]
    If we define 
    \[
    V=\frac{1}{N}\sum_{j=1}^N \nabla\omega(k_j),
    \]
    we can see that 
    \[
    \mathscr{G}=\begin{bmatrix}
        N\,I_d & N\,V \\ N\,V^t & \displaystyle\sum_{j=1}^N|\nabla\omega(k_j)|^2
    \end{bmatrix},
    \]
    so that 
    \[
    \det\mathscr{G}=N^d\sum_{j=1}^N|\nabla\omega(k_j)-V|^2,
    \]
    which is zero exactly on the coincidence set $C$. \\
    Now we ask whether this measure can be extended across $C$. We assume, for the rest of this remark, that $\nabla\omega$ is an injective local diffeomorphism. The condition $\det(\mathrm{Hess}\,\omega)\neq 0$ only guarantees that $\nabla\omega$ is a local diffeomorphism, and injectivity has to be checked directly; for KP-2, this is done in Lemma \ref{hessKP}. \\
    We observe that, if the resonance $\Gamma$ is unbalanced, that is, if the number of negative and positive signs is different, and if $0\notin X$, then the set $C$ is empty. In that case, in fact, since $\nabla\omega$ is injective, 
    \[
    C=\{(k_1,\ldots,k_N);\,k_1=\ldots=k_N\},
    \]
    and 
    \[
    \sum_{j=1}^Ns_jk_j=\Big(\sum_{j=1}^Ns_j\Big)k_1=0
    \]
    forces $k_1=0\notin X$. This is the case of KP-2, where $X=\{\xi>0\}$; on the other hand, for the Schr\"odinger equation, $X=\mathbb{R}^d$ and $\omega(0)=0$, so that $C=\{0\}$. We shall then focus on the balanced case. \\
    We just need to see that the singularity behaves like 
    \[
    \det\mathscr{G}\sim \mathrm{dist}(\cdot,C)^2, \qquad \mathrm{dist}(\cdot,C)\to 0,
    \]
    therefore 
    \[
    \frac{1}{\sqrt{\det\mathscr{G}}}\sim\frac{1}{\sqrt{\mathrm{dist}(\cdot,C)}}, \qquad \mathrm{dist}(\cdot,C)\to 0.
    \]
    In order for the singularity to be locally integrable, we need 
    \[
    \mathrm{codim}_\Gamma C\geq 2,
    \]
    that is, since 
    \[
    \mathrm{codim}_\Gamma C=\mathrm{dim}\,\Gamma-\mathrm{dim}\,C=dN-d-1-d=d(N-2)-1,
    \]
    the singularity is integrable if and only if 
    \[
    d(N-2)\geq 3,
    \]
    which is always the case if $d\geq 2$ and $N\geq 4$ (the resonance is balanced so $N$ must be even and at least 4). \\
    As a conclusion, in the regular case that we treated, the Leray measure extends uniquely across the coincidence set $C$ to a locally finite measure on all of $\Gamma$. 
\end{remark}

We now state and prove the main result of this work, that is going to allow us to conclude, for the KP-2 equation, that the scattering map is simply the identity.

\begin{theorem}\label{mainth}
    Consider the system with cubic Hamiltonian $H=H_0+H_3$, whose classical scattering operator 
    \[
    S=\mathrm{Id}+\sum_{N\geq 2}R_N
    \]
    satisfies \textbf{(S1)}-\textbf{(S3)}, and assume that there is an additional constant of motion $F$, of the form 
        \[
        F=F_0+F_{int},
        \]
        \[
        F_0=\int_X f(k)|a(t,k)|^2\,dk, 
        \]
        \begin{align*}
        F_{int}&=\sum_{n\geq3}\sum_{s_1,\ldots,s_n\in\{\pm 1\}}\int_{X^n}F^{(s_1,\ldots,s_n)}(k_1,\ldots,k_n)\,a^{(s_1)}(t,k_1)\ldots a^{(s_n)}(t,k_n) \\  &\qquad\qquad\qquad\qquad\qquad\qquad\quad\delta(s_1k_1+\ldots+s_nk_n)\,dk_1\ldots dk_n,
        \end{align*}
        with continuous coefficients. Let $N\geq 2$ and assume that $R_j=0$ for $2\leq j<N$. \\ 
    Then, on each resonance surface $\Gamma^{n+1,m}$, 
    \[
    \begin{cases}
    k+k_1+\ldots+k_n=k_{n+1}+\ldots+k_{n+m}, \\    \omega(k)+\omega(k_1)+\ldots+\omega(k_n)=\omega(k_{n+1})+\ldots+\omega(k_{n+m}), \\
    n+m=N
\end{cases}
    \]
    we have, in the sense of distributions,
    \[
    (f(k)+f(k_1)+\ldots+f(k_n)-f(k_{n+1})-\ldots-f(k_{n+m}))\,W_N^{n+1,m}=0.
    \]
    In particular, the amplitude $W_N^{n+1,m}$ vanishes on the open subset of $\Gamma^{n+1,m}$ where 
    \[
    f(k)+f(k_1)+\ldots+f(k_n)\neq f(k_{n+1})+\ldots+f(k_{n+m}).
    \]
\end{theorem}
\begin{proof}
    By assumption, $S=1+R_N+O(|c|^{N+1})$, so that, by Remark \ref{symplrmk}, 
    \[
    R_N=-i\frac{\partial T_N}{\partial\overline{c}}
    \]
    for a real homogeneous polynomial $T_N$ of degree $N+1$. By \textbf{(S3)}, we have $F_0(S(c))=F_0(c)$ for all $c$, that is, 
    \[
    \int_X f(k)(c(k)\overline{R(c)(k)}+\overline{c(k)}R(c)(k))\,dk+\int_X f(k)|R(c)(k)|^2\,dk=0.
    \]
    The first integral starts at degree $N+1$ in $c$, while the second one has degree at least $2N>N+1$. Therefore, the terms of degree $N+1$ give 
    \begin{align*}
    0&=2\,\mathrm{Re}\int_Xf(k)\overline{c(k)}R_N(c)(k)\,dk \\
    &=2\,\mathrm{Re}\Big(-i\int_Xf(k)\overline{c(k)}\frac{\partial T_N}{\partial\overline{c}}(k)\,dk\Big)=\frac{d}{d\theta}T_N(e^{i\theta f}c)\Big|_{\theta=0},
    \end{align*}
    where the last equality follows from the definition of the functional derivative, with the test direction $g=if c$. Now, replacing $c$ by $e^{i\theta f}c$ in the expression of $T_N$ given in Remark \ref{symplrmk}, we obtain 
    \begin{align*}
    0=i\sum_{p+q=N+1}\int&\Big(\sum_{j=1}^qf(l_j)-\sum_{i=1}^pf(k_i)\Big)T^{p,q}(k_1,\ldots,k_p;l_1,\ldots,l_q) \\
    &\qquad\overline{c(k_1)}\ldots\overline{c(k_p)}\,c(l_1)\ldots c(l_q)\,\delta(\sum_{i=1}^pk_i-\sum_{j=1}^ql_j)\,dk\,dl.
    \end{align*}
    Since $c$ is arbitrary and the kernels are symmetric, we have, for all $p$, $q$, in the sense of distributions,
    \[
    \Big(\sum_{j=1}^qf(l_j)-\sum_{i=1}^pf(k_i)\Big)T^{p,q}=0.
    \]
    We observe that the same identity holds with the choice $f=\omega$: indeed, by \textbf{(S1)}, $R_N(e^{-it\omega}c)=e^{-it\omega}R_N(c)$, so that the derivative of $T_N(e^{-it\omega}c)-T_N(c)$ with respect to $c$ vanishes; since $T_N$ is homogeneous, $T_N$ is invariant under the free flow, which gives 
    \[
    \frac{d}{d\theta}T_N(e^{i\theta\omega}c)\Big|_{\theta=0}=0.
    \]
    This shows that the kernels $T^{p,q}$ are supported on the energy shell, that is, on the resonance manifolds $\Gamma^{p,q}$: the factor $\delta(\omega(k)+\ldots-\omega(k_{n+m}))$ in the structure of the scattering operator is a consequence of \textbf{(S1)}, independently of the explicit computation of the iterations. Finally, recalling that $W^{n+1,m}_N=-i(n+1)T^{n+1,m}$, we have our conclusion. 
\end{proof}

\begin{remark}\label{elastic}
    Theorem \ref{mainth} shows that $W_N^{n+1,m}$ is supported on the closed set 
    \[
    Z_f=\Gamma^{n+1,m}\cap\{f(k)+f(k_1)+\ldots+f(k_n)=f(k_{n+1})+\ldots+f(k_{n+m})\}.
    \]
    If $n+1=m$, the set $Z_f$ always contains the \textit{trivial} resonances, that is, the configurations in which the outgoing momenta $k_{n+1},\ldots,k_{n+m}$ are a permutation of the incoming ones $k,k_1,\ldots,k_n$, whatever the function $f$ is. Therefore, the argument cannot exclude an amplitude concentrated on the trivial resonances. This is not a technical point: an \textit{elastic} map of the form 
    \[
    S(c)(k)=c(k)\,e^{i\Phi(k;|c|^2)}
    \]
    commutes with the free flow, is symplectic for suitable phases $\Phi$, and preserves every quadratic functional 
    \[
    F_0=\int_Xf(k)|c(k)|^2\,dk,
    \]
    while its kernel is concentrated on the trivial resonances. In dimension $d=1$, the trivial resonances typically exhaust the four-wave resonance manifolds, and such phase shifts cannot be excluded by this argument. In dimension $d\geq 2$, the trivial resonances form a set of zero Leray measure in $\Gamma^{m,m}$ (its codimension is $d(m-1)-1\geq 1$), so that they give no contribution as long as the amplitudes are locally integrable functions on the resonance manifolds. This motivates the following assumption.
    \begin{enumerate}
        \item [\textbf{(R)}] For every $N\geq 2$, if $R_j=0$ for $2\leq j<N$, then the amplitudes $W_N^{n+1,m}$, $n+m=N$, are locally integrable on $\Gamma^{n+1,m}$ with respect to the Leray measure, that is, the kernel of $R_N$ is absolutely continuous with respect to the Leray measure on $\Gamma^{n+1,m}$.
    \end{enumerate}
    As we shall see, for KP-2 this assumption is verified at the first nontrivial order $N=3$.
\end{remark}

\begin{definition}
    Let $K=(k,k_1,\ldots,k_N)\in\Gamma^{n+1,m}$. \\ 
    We say that a dispersion law $\omega$ is \textit{degenerative} at $K$ if there are a neighborhood $\Lambda_K\subset\Gamma^{n+1,m}$ of $K$, an open set $U\subseteq X$ containing the projections of $\Lambda_K$ on each factor $X$, and a function $f\in C^\infty(U)$ which is not of the form $a\omega(k)+\langle b,k\rangle+c$ on any open subset of $U$, with $c=0$ if $n+1\neq m$ and $c$ arbitrary if $n+1=m$, satisfying 
    \[
    f(k)+f(k_1)+\ldots+f(k_n)=f(k_{n+1})+\ldots+f(k_{n+m}) \quad\text{ in } \Lambda_K;
    \]
    If the condition on $f$ is verified in a region $\Lambda\subset\Gamma^{n+1,m}$, we say that $\omega$ is degenerative in $\Lambda$. \\
    According to Theorem \ref{mainth}, the amplitudes $W^{n+1,m}$ turn into zero in $\Gamma^{n+1,m}\setminus\Lambda$. \\
    If $\Lambda=\Gamma^{n+1,m}$, we call the dispersion law \textit{completely degenerative}, whereas if a domain $\Lambda$ exists but it does not coincide with $\Gamma^{n+1,m}$, we call it \textit{partially degenerative}. \\
    A dispersion law $\omega$ is \textit{non-degenerative} if there is no point $K\in\Gamma^{n+1,m}$ around which $\omega$ is degenerative. 
\end{definition}

We stress that the definition is local: the function $f$ is only defined near the projections of $K$, consistently with the proof of non-degeneracy given in Proposition \ref{nondegKP-2}.

\begin{remark}
    We point out that degeneracy is always related to a specific resonance manifold $\Gamma^{n+1,m}$. 
\end{remark}

\begin{corollary}\label{corollary_imp}
    With the notation of Theorem \ref{mainth}, assume that $X$ is connected, that $\omega$ is real analytic and non-degenerative with respect to all resonance manifolds, and that the system admits an additional integral of motion $F$, with $f$ real analytic on $X$ and not of the form $a\omega(k)+\langle b,k\rangle+c$. If the amplitudes satisfy \textbf{(R)}, then the scattering operator is the identity. 
\end{corollary}
\begin{proof}
    We argue by induction on $N$. Assume that $R_j=0$ for $2\leq j<N$. By Theorem \ref{mainth}, $W_N^{n+1,m}$ vanishes outside the closed set $Z_f$ of Remark \ref{elastic}. Since $f$ is analytic and $X$ is connected, $f$ is not of the form $a\omega(k)+\langle b,k\rangle+c$ on any open subset of $X$ (otherwise, by analytic continuation, it would be so on $X$). Therefore, if $Z_f$ contained a relatively open subset $\Lambda$ of $\Gamma^{n+1,m}$, the dispersion law would be degenerative in $\Lambda$, which is excluded. Hence $Z_f$ has empty interior in $\Gamma^{n+1,m}$; since $Z_f$ is an analytic subset of the analytic manifold $\Gamma^{n+1,m}\setminus C$, it has zero Leray measure. By \textbf{(R)}, $W_N^{n+1,m}$ is a locally integrable function which vanishes almost everywhere, therefore $R_N=0$. 
\end{proof}

\section{Proof for the KP-2 Equation}
In this Section, we adapt the general theory developed in Section 2.2 to the KP-2 equation, we prove that it satisfies the assumptions of Corollary \ref{corollary_imp}, and we prove Theorem \ref{KPmain}. \\
First, we adapt the quantities of interest to the language of Hamiltonian systems. \\
We are going to see that, for this particular Hamiltonian system, we have 
\[
d=2, \qquad X=\{k=(\xi,\eta)\in\mathbb{R}^2\,;\,\xi>0\}.
\]

\begin{theorem}\label{canonical}
Let $u$ be a solution to the KP-2 equation. We have, in canonical variables 
\[
a(t,k)=a(t,\xi,\eta)=\frac{1}{2\pi\sqrt{\xi}}\,\overline{\widehat{u}(t,\xi,\eta)}=\frac{1}{2\pi\sqrt{\xi}}\,\widehat{u}(t,-\xi,-\eta), \qquad\xi>0,
\]
that KP-2 is equivalent to
\[
i\partial_t a=\frac{\partial H}{\partial\overline{a}},
\]
with
\begin{align*}
H=H_0+H_3,
\end{align*}
and
\[
H_0=\int_{\xi>0}\omega(\xi,\eta)|a(\xi,\eta)|^2\,d\xi\,d\eta 
\]
\begin{align*}
H_3=\int_{\xi_j>0}\sqrt{\xi_1\xi_2\xi_3}\,(a(t,k_1)a(t,k_2)\overline{a(t,k_3)}&+\overline{a(t,k_1)}\,\overline{a(t,k_2)}a(t,k_3)) \\
&\delta(k_1+k_2-k_3)\,dk_1\,dk_2\,dk_3
\end{align*}
where 
\[
\omega(\xi,\eta)=\xi^3-3\frac{\eta^2}{\xi}
\]
is the dispersion law of KP-2, and where the expression of $H_3$ holds up to a nonzero multiplicative constant $\kappa$, depending on the normalizations of the Fourier transform. In particular, 
\[
V^{(1,1,1)}(k_1,k_2,k_3)=0, \qquad V^{(1,1,-1)}(k_1,k_2,k_3)=\kappa\sqrt{\xi_1 \xi_2 \xi_3}.
\]
\end{theorem}
We point out that the complex conjugation in the definition of the canonical variable is necessary. In fact, the linear KP-2 flow is $\partial_t\widehat{u}=i\omega\widehat{u}$, while the Hamilton equation 
\[
i\partial_ta=\frac{\partial H_0}{\partial\overline{a}}=\omega a
\]
gives $\partial_ta=-i\omega a$. Since $\omega(-k)=-\omega(k)$, the variable $\widehat{u}(t,-k)/\sqrt{\xi}$ has the correct evolution, while $\widehat{u}(t,k)/\sqrt{\xi}$ would describe the flow backward in time. Of course, the conclusion $S=\mathrm{Id}$ is invariant under the change $\omega\mapsto-\omega$.

\begin{remark}\label{conj_u}
    Since the state $u$ is real, we have that 
    \[
    \widehat{u}(-k)=\overline{\widehat{u}(k)}.
    \]
\end{remark}

\begin{proof}
    We prove first that the energy, which is 
    \[
    H(u)=\int_{\mathbb{R}^2}\frac{1}{2}(\partial_x u)^2-u^3-\frac{3}{2}(\partial_x^{-1}(\partial_y u))^2\,dx\,dy,
    \]
    can be expressed as $H=H_0+H_{int}$ in canonical variables. The quadratic part is 
    \begin{align*}
        H_0&=\frac{1}{2}|\!|\partial_x u|\!|_{L^2}^2-\frac{3}{2}|\!|\partial_x^{-1}(\partial_y u)|\!|_{L^2}^2 \\
        &=\frac{1}{(2\pi)^2}\Big(\frac{1}{2}|\!|\xi\,\widehat{u}|\!|_{L^2}^2-\frac{3}{2}|\!|\frac{\eta}{\xi}\,\widehat{u}|\!|_{L^2}^2\Big) \\
        &=\frac{1}{(2\pi)^2}\int_{\mathbb{R}^2}(\frac{1}{2}\xi^2-\frac{3}{2}\frac{\eta^2}{\xi^2})|\widehat{u}(\xi,\eta)|^2\,d\xi\,d\eta \\
        &=\frac{1}{(2\pi)^2}\int_{\xi>0}(\frac{1}{2}\xi^2-\frac{3}{2}\frac{\eta^2}{\xi^2})|\widehat{u}(\xi,\eta)|^2\,d\xi\,d\eta \\
        &\qquad\quad+\frac{1}{(2\pi)^2}\int_{\xi<0}(\frac{1}{2}\xi^2-\frac{3}{2}\frac{\eta^2}{\xi^2})|\widehat{u}(\xi,\eta)|^2\,d\xi\,d\eta.
    \end{align*}
    The second term, with $\xi<0$, actually coincides with the one with $\xi>0$ by Remark \ref{conj_u}. The change of variables $k\to-k$ yields
    \begin{align*}
        \int_{\xi<0}(\frac{1}{2}\xi^2-\frac{3}{2}\frac{\eta^2}{\xi^2})|\widehat{u}(\xi,\eta)|^2\,d\xi\,d\eta&=\int_{\xi>0}(\frac{1}{2}\xi^2-\frac{3}{2}\frac{\eta^2}{\xi^2})|\widehat{u}(-\xi,-\eta)|^2\,d\xi\,d\eta \\
        &=\int_{\xi>0}(\frac{1}{2}\xi^2-\frac{3}{2}\frac{\eta^2}{\xi^2})|\widehat{u}(\xi,\eta)|^2\,d\xi\,d\eta.
    \end{align*}
    Of course, if we express the Fourier variable $\widehat{u}(k)$ in terms of the canonical variable $a(k)$, that is, $|\widehat{u}(k)|^2=(2\pi)^2\xi|a(k)|^2$ for $\xi>0$, we get 
    \[
    H_0=\int_{\xi>0}(\xi^3-3\frac{\eta^2}{\xi})|a(\xi,\eta)|^2\,d\xi\,d\eta.
    \]
    The interaction term is treated passing to Fourier variables, 
    \begin{align*}
    \int_{\mathbb{R}^2}u^3\,dk&=\int_{\mathbb{R}^2}(\int_{\mathbb{R}^2}e^{i\langle k,h_1\rangle}\widehat{u}(h_1)\,dh_1)(\int_{\mathbb{R}^2}e^{i\langle k,h_2\rangle}\widehat{u}(h_2)\,dh_2)(\int_{\mathbb{R}^2}e^{i\langle k,h_3\rangle}\widehat{u}(h_3)\,dh_3)\,dk \\
    &=-\int_{\xi_j>0}\widehat{u}(k_1)\widehat{u}(k_2)\overline{\widehat{u}(k_3)}\int_{\mathbb{R}^2}e^{i\langle k,k_1+k_2-k_3\rangle}\,dk\,dk_j \\
    &\qquad\qquad -\int_{\xi_j<0}\widehat{u}(k_1)\widehat{u}(k_2)\overline{\widehat{u}(k_3)}\int_{\mathbb{R}^2}e^{i\langle k,k_1+k_2-k_3\rangle}\,dk\,dk_j.
    \end{align*}
    We conclude observing that 
    \[
    \int_{\mathbb{R}^2}e^{i\langle k,k_1+k_2-k_3\rangle}\,dk=(2\pi)^2\delta(k_1+k_2-k_3)
    \]
    and that Remark \ref{conj_u} implies that the integral for $\xi_j<0$ is simply the complex conjugate of the first one. Here we do not keep track of the multiplicative constants coming from the normalization of the Fourier transform and from the combinatorics: since the frequencies satisfy $h_1+h_2+h_3=0$, exactly one of them has a sign different from the others, and each configuration appears three times, according to its position. These constants only multiply $H_3$ by a nonzero constant $\kappa$, which is irrelevant for our purposes, since the coefficient $V$ enters the amplitudes $W_N$ through the product of $N-1$ factors, and our conclusions concern the vanishing of the amplitudes. In terms of the canonical variables, $\widehat{u}(k)=2\pi\sqrt{\xi}\,\overline{a(k)}$ for $\xi>0$ (the factor $2\pi$ makes the quadratic part exactly equal to $H_0$, by Plancherel's theorem), and the conjugation exchanges the two terms in $H_3$, which has therefore the same form. \\
    To finish the proof, we show that KP-2 is equivalent to the Hamiltonian system
    \[
    i\partial_t a=\frac{\partial H}{\partial\overline{a}}.
    \]
    Using the definition of functional derivative, we see that this equation, explicitly, is 
    \begin{align*}
        i\partial_t a(t,k)=\omega(k)a(t,k)&+\int_{\xi_j>0}\sqrt{\xi\xi_1\xi_2}\,a(t,k_1)a(t,k_2)\delta(-k+k_1+k_2)\,dk_1\,dk_2 \\        &+2\int_{\xi_j>0}\sqrt{\xi\xi_1\xi_2}\,a(t,k_1)\overline{a(t,k_2)}\delta(-k+k_1-k_2)\,dk_1\,dk_2.
    \end{align*}
    Repeating the calculations done above, with 
    \[
    u(t,r)=\frac{1}{2\pi}\int_{\xi>0}\sqrt{\xi}\,(\overline{a(t,k)}e^{i\langle r,k\rangle}+a(t,k)e^{-i\langle r,k\rangle})\,dk,
    \]
    we recover the Fourier transform of KP-2, concluding thus the proof. 
\end{proof}

\begin{remark}
    The canonical variables give a natural interpretation of the critical space of Hadac, Herr and Koch. In fact, by Remark \ref{conj_u},
    \[
    |\!|a|\!|_{L^2(X)}^2=\frac{1}{(2\pi)^2}\int_{\xi>0}\frac{|\widehat{u}(\xi,\eta)|^2}{\xi}\,d\xi\,d\eta=\frac{1}{8\pi^2}\int_{\mathbb{R}^2}\frac{|\widehat{u}(\xi,\eta)|^2}{|\xi|}\,d\xi\,d\eta=\frac{1}{8\pi^2}|\!|u|\!|_{\dot{H}^{-1/2,0}}^2,
    \]
    that is, the scaling-critical space $\dot{H}^{-1/2,0}(\mathbb{R}^2)$ is exactly $L^2(X)$ in canonical variables.
\end{remark}

\begin{lemma}\label{hessKP}
    Let 
    \[
    \omega(\xi,\eta)=\xi^3-3\frac{\eta^2}{\xi}.
    \]
    be the dispersion law of KP-2. Then 
    \[
    \det(\mathrm{Hess}\,\omega)=-36\neq 0.
    \]
    Consequently, the map $\nabla\omega:X\to\mathbb{R}^2$ is a local diffeomorphism. Moreover, $\nabla\omega$ is injective on $X$.
\end{lemma}
\begin{proof}
    We have 
    \[
    \partial_\xi\omega=3\xi^2+3\frac{\eta^2}{\xi^2}, \qquad \partial_\eta\omega=-6\frac{\eta}{\xi},
    \]
    \[
    \partial_\xi^2\omega=6\xi-6\frac{\eta^2}{\xi^3}, \qquad \partial_\eta^2\omega=-\frac{6}{\xi}, \qquad \partial_\xi\partial_\eta\omega=6\frac{\eta}{\xi^2},
    \]
    so that 
    \[
    \det(\mathrm{Hess}\,\omega)=(6\xi-6\frac{\eta^2}{\xi^3})(-\frac{6}{\xi})-36\frac{\eta^2}{\xi^4}=-36.
    \]
    As regards injectivity, if $\nabla\omega(\xi,\eta)=(A,B)$, then $\eta=-B\xi/6$ and $A=3\xi^2+B^2/12$, so that $\xi=((A-B^2/12)/3)^{1/2}$ is uniquely determined, since $\xi>0$, and so is $\eta$.
\end{proof}

\begin{prop}\label{nondegKP-2}
    The dispersion law of KP-2 is non-degenerative with respect to every resonance surface $\Gamma^{n+1,m}$. 
\end{prop}
\begin{proof}
    Let $k_1=(\xi_1,\eta_1)$, $k_2=(\xi_2,\eta_2)\in\mathbb{R}^2$, $\xi_j>0$. The set $\Gamma^{1,2}$ is defined by the equation
    \[
    (\xi_1+\xi_2)^3-\frac{3(\eta_1+\eta_2)^2}{\xi_1+\xi_2}=\xi_1^3-\frac{3\eta_1^2}{\xi_1}+\xi_2^3-\frac{3\eta_2^2}{\xi_2},
    \]
    that is, 
    \[
    \xi_1^2\xi_2^2(\xi_1+\xi_2)^2=-(\xi_1\eta_2-\xi_2\eta_1)^2,
    \]
    which has no solutions if $\xi_j>0$, so $\Gamma^{1,2}=\varnothing$. More explicitly, 
    \[
    \omega(k_1+k_2)-\omega(k_1)-\omega(k_2)=3\xi_1\xi_2(\xi_1+\xi_2)+\frac{3(\xi_1\eta_2-\xi_2\eta_1)^2}{\xi_1\xi_2(\xi_1+\xi_2)}>0.
    \]
    In fact, we have just proved that the dispersion law of KP-2 is strictly super-additive, therefore it also holds that 
    \[
    \omega(\sum_{j=1}^m k_j)>\sum_{j=1}^m\omega(k_j),
    \]
    proving that every resonance manifold $\Gamma^{1,m}$ is empty, and, by symmetry, the same holds for $\Gamma^{m,1}$. In particular, all the three-wave resonances are empty. \\
    It remains to study the case of at least two incoming waves. Unlike the previous case, if $n+1,m\geq 2$, the manifolds $\Gamma^{n+1,m}$ can be non-empty. For instance, the surface $\Gamma^{2,2}$, given by 
    \[
    k+k_1=k_2+k_3, \qquad \omega(k)+\omega(k_1)=\omega(k_2)+\omega(k_3),
    \]
    contains the trivial solution 
    \[
    k=k_2, \qquad k_1=k_3.
    \]
    To prove non-degeneracy, we need to show that any smooth function $f$ satisfying 
    \[
    f(k)+f(k_1)=f(k_2)+f(k_3) \qquad\text{ on an open subset }\Lambda\subseteq\Gamma^{2,2}
    \]
    must be of the trivial form $a\omega(k)+\langle b,k\rangle+c$ on some open subset of the projections of $\Lambda$. We define the constraints 
    \[
    g_1(k,k_1,k_2,k_3)=\xi+\xi_1-\xi_2-\xi_3, 
    \]
    \[
    g_2(k,k_1,k_2,k_3)=\eta+\eta_1-\eta_2-\eta_3, 
    \]
    \[
    g_3(k,k_1,k_2,k_3)=\omega(k)+\omega(k_1)-\omega(k_2)-\omega(k_3).
    \]
    Of course $\Gamma^{2,2}=\{(k,k_1,k_2,k_3);\,g_j(k,k_1,k_2,k_3)=0, \ j=1,2,3\}$. By the Lagrange multipliers theorem, if the function $G:X^4\to\mathbb{R}$,
    \[
    G(k,k_1,k_2,k_3)=f(k)+f(k_1)-f(k_2)-f(k_3)
    \]
    is zero on $\Lambda$, then there exist multipliers $\lambda_1$, $\lambda_2$, $\lambda_3$ such that, at each regular point $(k,k_1,k_2,k_3)\in\Lambda$ (that is, a point where the gradients of the constraints are linearly independent, which is the case unless $\nabla\omega(k)=\nabla\omega(k_1)=\nabla\omega(k_2)=\nabla\omega(k_3)$, that is, by Lemma \ref{hessKP}, unless all the momenta coincide),
    \[
    \nabla G(k,k_1,k_2,k_3)=\sum_{j=1}^3\lambda_j(k,k_1,k_2,k_3)\nabla g_j(k,k_1,k_2,k_3). 
    \]
    Taking the gradients with respect to each $k_j$, this is just 
    \[
    \nabla f(k_j)=\begin{bmatrix} \lambda_1 \\ \lambda_2\end{bmatrix}+\lambda_3\nabla\omega(k_j),
    \]
    with the multipliers $\lambda_j$ depending on $(k,k_1,k_2,k_3)\in\Gamma^{2,2}$. Now, considering this equality for two different indices and subtracting, we get to 
    \begin{equation}\label{eq:pairwise-22}
    \nabla f(k_i)-\nabla f(k_j)=\lambda_3(k,k_1,k_2,k_3)(\nabla\omega(k_i)-\nabla\omega(k_j)).
    \end{equation}
    We need to show that, actually, $\lambda_3$ is constant. \\
    Now, we observe that the multiplier $\lambda_3$ only depends on the pair of momenta involved. In fact, by Lemma \ref{hessKP}, if $q\neq q_1$ then $\nabla\omega(q)\neq\nabla\omega(q_1)$, so that, whenever the vectors $\nabla f(q)-\nabla f(q_1)$ and $\nabla\omega(q)-\nabla\omega(q_1)$ are parallel, there is a unique scalar $\lambda(q,q_1)$ such that 
    \[
    \nabla f(q)-\nabla f(q_1)=\lambda(q,q_1)(\nabla\omega(q)-\nabla\omega(q_1)).
    \]
    By \eqref{eq:pairwise-22}, this is the case for every pair of distinct momenta appearing in a point of $\Lambda$, and $\lambda(k_i,k_j)=\lambda_3(k,k_1,k_2,k_3)$ for all $i\neq j$. \\
    Let now $K=(k,k_1,k_2,k_3)\in\Lambda$ be a point in general position, that is, such that $\nabla\omega(k)$, $\nabla\omega(k_1)$, $\nabla\omega(k_2)$, $\nabla\omega(k_3)$ are distinct and $\nabla\omega(k)$, $\nabla\omega(k_1)$, $\nabla\omega(k_2)$ are not aligned (since $\nabla\omega$ is a local diffeomorphism and $\Lambda$ is an open subset of the $5$-dimensional manifold $\Gamma^{2,2}$, such points exist in $\Lambda$). The projection $(k,k_1,k_2,k_3)\mapsto(k,k_1)$ is a submersion of $\Gamma^{2,2}$ at $K$: once $(k,k_1)$ is fixed, the remaining unknown $k_2$ must satisfy 
    \[
    \omega(k_2)+\omega(k+k_1-k_2)=\omega(k)+\omega(k_1),
    \]
    whose gradient with respect to $k_2$ is $\nabla\omega(k_2)-\nabla\omega(k_3)\neq 0$, so that the implicit function theorem applies. In the same way, the projections onto the pairs $(k,k_2)$ and $(k_1,k_2)$ are submersions at $K$. Therefore, there are neighborhoods $\mathcal{N}$, $\mathcal{N}_1$, $\mathcal{N}_2$ of $k$, $k_1$, $k_2$ such that $\lambda(q,q_1)$, $\lambda(q,q_2)$ and $\lambda(q_1,q_2)$ are defined for all $q\in\mathcal{N}$, $q_1\in\mathcal{N}_1$, $q_2\in\mathcal{N}_2$, and, up to shrinking them, $\nabla\omega(q)$, $\nabla\omega(q_1)$, $\nabla\omega(q_2)$ are not aligned. \\
    Let $q\in\mathcal{N}$, $q_1\in\mathcal{N}_1$, $q_2\in\mathcal{N}_2$. From the relations above, applied to the three pairs, and the identity
    \[
    \nabla f(q) - \nabla f(q_2) = (\nabla f(q) - \nabla f(q_1)) + (\nabla f(q_1) - \nabla f(q_2)),
    \]
    we obtain
    \[
    \lambda(q, q_2)(\nabla\omega(q) - \nabla\omega(q_2)) = \lambda(q, q_1)(\nabla\omega(q) - \nabla\omega(q_1)) + \lambda(q_1, q_2)(\nabla\omega(q_1) - \nabla\omega(q_2)).
    \]
    Using 
    \[
    \nabla\omega(q) - \nabla\omega(q_2) = (\nabla\omega(q) - \nabla\omega(q_1)) + (\nabla\omega(q_1) - \nabla\omega(q_2))
    \]
    and collecting,
    \[
    (\lambda(q, q_2) - \lambda(q, q_1))\,w_1 + (\lambda(q, q_2) - \lambda(q_1, q_2))\,w_2 = 0,
    \]
    where $w_1 = \nabla\omega(q) - \nabla\omega(q_1)$ and $w_2 = \nabla\omega(q_1) - \nabla\omega(q_2)$. Since $w_1, w_2$ are linearly independent (the three points being not aligned), both coefficients vanish:
    \[
    \lambda(q, q_1) = \lambda(q, q_2) = \lambda(q_1, q_2)\qquad\text{ for all }(q,q_1,q_2)\in\mathcal{N}\times\mathcal{N}_1\times\mathcal{N}_2.
    \]
    The first equality shows that $\lambda(q,q_1)$ does not depend on $q_1$, the second one that $\lambda(q,q_2)$ does not depend on $q$. Hence $\lambda$ is constant on $\mathcal{N}\times\mathcal{N}_1$, that is, 
    \[
    \lambda=a\in\mathbb{R}. 
    \]
    Now, the relation $\nabla f(q)-\nabla f(q_1)=a(\nabla\omega(q)-\nabla\omega(q_1))$ for $q\in\mathcal{N}$, $q_1\in\mathcal{N}_1$ shows that $\nabla(f-a\omega)$ is a constant vector $b$ on $\mathcal{N}$, and integration gives 
    \[
    f(k)=a\omega(k)+\langle b,k\rangle+c, \qquad k\in\mathcal{N},
    \]
    that is, $f$ is of the trivial form on an open subset of the projections of $\Lambda$, which is exactly what is excluded in the Definition of degeneracy. Therefore, $\omega$ is not degenerative at points of $\Gamma^{2,2}$, which is the non-degeneracy on $\Gamma^{2,2}$. \\
    The proof for higher order resonances is identical: at a regular point of $\Gamma^{n+1,m}$, the Lagrange multipliers theorem gives $\nabla f(k_j)=\mu+\lambda\nabla\omega(k_j)$ for all the momenta $k_j$, with the same multipliers $\mu\in\mathbb{R}^2$ and $\lambda\in\mathbb{R}$, the projections onto pairs of momenta are submersions at points in general position (there are even more free variables), and the argument above applies without changes (if $\Gamma^{n+1,m}$ is empty, there is nothing to prove). This leads, on $\Gamma^{n+1,m}$, to functions of the form 
    \[
    f(k)=a\omega(k)+\langle b,k\rangle+c.
    \]
    We just need to verify that 
    \[
    f(k)+\ldots+f(k_n)=f(k_{n+1})+\ldots+f(k_{n+m})
    \] 
    if and only if 
    \[
    (n+1-m)c=0,
    \]
    that is, $c$ is arbitrary if $n+1=m$ and is necessarily zero if $n+1\neq m$. 
    \end{proof}

\begin{prop}\label{motioninvKP-2}
    The KP-2 equation admits a Lax pair representation and, consequently, infinitely many conserved quantities.
\end{prop}
\begin{proof}
    It is easy to verify by hand that the pair 
    \[
    L=\partial_x^2+u, 
    \]
    \[
    M=-4\partial_x^3-6u\partial_x-3\partial_x u-3\partial_x^{-1}\partial_y u,
    \]
    is a Lax pair for KP-2. To this Lax pair are associated the linear problems
    \[
    \partial_y\psi =L\psi, \qquad \partial_t\psi=M\psi,
    \]
    which, as a system, is overdetermined and must satisfy the compatibility condition 
    \[
    \partial_t\partial_y\psi=\partial_y\partial_t\psi,
    \]
    that is, 
    \[
    \partial_t L-\partial_yM-[M,L]=0.
    \]
    Here the operator $\partial_t L$ is defined as
    \[
    (\partial_t L)\varphi=\partial_t (L\varphi)=\partial_t(\partial_x^2\varphi+u\varphi)=(\partial_t u)\varphi,\qquad\varphi\in\mathscr{S}(\mathbb{R}^2_{(x,y)}),
    \]
    and similarly for $\partial_yM$. We can see by direct calculations that 
    \[
    \partial_t L-\partial_yM-[M,L]=\partial_tu+6u\partial_xu+\partial_x^3 u+3\partial_x^{-1}\partial_y^2 u,
    \]
    so that the compatibility condition is exactly equivalent to KP-2. Of course this equality has to be understood as an equality between operators. In fact, setting $w=\partial_x^{-1}\partial_yu$, a direct computation gives 
    \[
    [L,M]=(\partial_x^3u+6u\partial_xu-3\partial_x\partial_yu)-6\partial_yu\,\partial_x,
    \]
    the terms containing $\partial_x^2$ cancelling out, while $\partial_yM=-6\partial_yu\,\partial_x-3\partial_x\partial_yu-3\partial_x^{-1}\partial_y^2u$. \\
    Now, from the Lax representation, we can derive a hierarchy of motion invariants, as follows. We consider the problem 
    \[
    \partial_y\psi=L\psi
    \]
    and we make the WKB-type ansatz that the solution has the form 
    \[
    \psi(t,x,y;\lambda)=e^{-\lambda x+\lambda^2y+4\lambda^3t+\partial_x^{-1}\chi(t,x,y;\lambda)},
    \]
    where $\lambda$ is a spectral parameter (the term $4\lambda^3t$ accounts for the leading term of $M$, and plays no role in the first equation). If we divide the equation by $\psi$, we have the logarithmic derivatives 
    \[
    \frac{\partial_y\psi}{\psi}\qquad\text{ and }\qquad\frac{\partial_x^2\psi}{\psi},
    \]
    which are deduced as follows. Of course 
    \[
    \frac{\partial_y\psi}{\psi}=\lambda^2+\partial_x^{-1}\partial_y\chi.
    \]
    Now, 
    \[
    \frac{\partial_x\psi}{\psi}=-\lambda+\chi,
    \]
    hence 
    \[
    \partial_x^2\psi=\partial_x(\psi(-\lambda+\chi))=\partial_x\psi(-\lambda+\chi)+\psi\partial_x\chi.
    \]
    Dividing by $\psi$, we have 
    \[
    \frac{\partial_x^2\psi}{\psi}=(-\lambda+\chi)^2+\partial_x\chi.
    \]
    Plugging these expressions into the linear equation, we have 
    \[
    2\lambda\chi=u+\partial_x\chi+\chi^2-\partial_x^{-1}\partial_y\chi.
    \]
    At this point we can perform a series expansion with powers of $(2\lambda)^{-1}$,
    \[
    \chi(t,x,y;\lambda)=\sum_{j\geq 1}\frac{\chi_j(t,x,y)}{(2\lambda)^j},
    \]
    and study the equation order by order, comparing each coefficient. We obtain that, at order 0, we have 
    \[
    \chi_1=u,
    \]
    while at order $m$ we have 
    \[
    \chi_{m+1}=\sum_{j=1}^{m-1}\chi_j\chi_{m-j}+P\chi_m,\qquad P=\partial_x-\partial_x^{-1}\partial_y.
    \]
    The first linear Lax problem is thus giving us the quantities $\chi_m$. We shall prove, using the second Lax equation, that the integrals 
    \[
    I_m(t)=\int_{\mathbb{R}^2}\chi_m(t,x,y)\,dx\,dy
    \]
    are indeed motion invariants for KP-2. \\
    First, we need to compute the equation 
    \[
    \partial_t \psi=M\psi
    \]
    for 
    \[
    \psi(t,x,y;\lambda)=e^{-\lambda x+\lambda^2y+4\lambda^3t+\partial_x^{-1}\chi(t,x,y;\lambda)}.
    \]
    Since 
    \[
    \frac{\partial_t\psi}{\psi}=4\lambda^3+\partial_x^{-1}\partial_t\chi,
    \]
    we obtain 
    \[
    \partial_t\chi=\partial_x(\frac{M\psi}{\psi}-4\lambda^3)=\partial_x(\frac{M\psi}{\psi}).
    \]
    We compute explicitly $M\psi/\psi$, and we see that 
    \[
    \frac{\partial_x^3\psi}{\psi}=(-\lambda+\chi)^3+3(-\lambda+\chi)\partial_x\chi+\partial_x^2\chi.
    \]
    The other terms in $M\psi/\psi$ are immediate. Expanding, we have 
    \[
    \frac{M\psi}{\psi}=-4(-\lambda+\chi)^3-12(-\lambda+\chi)\partial_x\chi-4\partial_x^2\chi-6u(-\lambda+\chi)-3\partial_xu-3\partial_x^{-1}\partial_y u.
    \]
    Developing    
    \[
    \chi(t,x,y;\lambda)=\sum_{j\geq 1}\frac{\chi_j(t,x,y)}{(2\lambda)^j},
    \]
    a direct computation, using $\chi_1=u$ and the recursion relation, shows that the terms of order $2$, $1$ and $0$ in $\lambda$ all vanish (for instance, at order $1$, the contribution $-12\lambda^2\chi_1/(2\lambda)=-6\lambda u$ of the cubic term cancels with the term $6\lambda u$ coming from $-6u(-\lambda+\chi)$), therefore we obtain an expression of the form 
    \[
    \frac{M\psi}{\psi}=4\lambda^3+\sum_{j\geq 1}\frac{F_j}{(2\lambda)^j},
    \]
    where $F_j$ are differential polynomials in $\chi_1,\ldots,\chi_{j+2}$. \\
    Going back to the Lax equation, we have 
    \[
    \partial_t\chi=\partial_x(\frac{M\psi}{\psi}) \qquad\text{ if and only if }\qquad \partial_t\chi_m=\partial_xF_m\quad\text{ for all } m.
    \]
    We observe that each of the $F_m$ contains terms that are combinations of $u$, $\partial_x u$, $\partial_yu$, $\partial_x^{-1}\partial_y u$, and that, if $u$ decays sufficiently fast and satisfies the usual zero-mass constraints which make the antiderivatives $\partial_x^{-1}$ well defined (see \cite{MST2007mass}), we have 
    \[
    \frac{d}{dt}\int_{\mathbb{R}^2}\chi_m\,dx\,dy=\int_{\mathbb{R}^2}\partial_t\chi_m\,dx\,dy=\int_{\mathbb{R}^2}\partial_x F_m\,dx\,dy=0.
    \]
    We can further calculate explicitly the coefficient of the linear part of $m$-th invariant in canonical variables. In particular, if we write 
    \[
    I_m(t)=\int_X f_m(k)|a(t,k)|^2\,dk+\ldots,
    \]
    we have, using the recursion relation for $\chi_m$ given above, 
    \[
    f_m(\xi,\eta)=\frac{1}{2i}((i\xi-\frac{\eta}{\xi})^{m-2}-(-i\xi-\frac{\eta}{\xi})^{m-2}), \qquad m\geq 2.
    \]
    Here, up to a multiplicative constant, $f_m=\mathrm{Im}\,(p^{m-2})$, where 
    \[
    p(\xi,\eta)=i\xi-\frac{\eta}{\xi}
    \]
    is the symbol of $P$: in fact, the quadratic part of $I_m$ is given by the sum of the integrals of the products $(P^{j}u)(P^{m-3-j}u)$, and $p(-k)=\overline{p(k)}$. In particular, $m=3$ and $m=4$ give $f_3=\xi$ and $f_4=-2\eta$, corresponding to the $L^2$ norm and to the momentum, while $m=5$ corresponds to the energy, 
    \[
    f_5(\xi,\eta)=-\omega(\xi,\eta).
    \]
    For each $m\geq 6$, there corresponds a nontrivial conserved quantity for KP-2, since $f_m$ is a function of degree $m-2\geq 4$ in $(\xi,\eta/\xi)$ and therefore it is not of the form $a\omega(k)+\langle b,k\rangle+c$. In particular, for example, 
    \[
    f_6(\xi,\eta)=4\eta(\xi^2-\frac{\eta^2}{\xi^2}).
    \]
    Moreover, the functions $f_m$ are rational, hence real analytic on $X$, and the interaction parts of the invariants $I_m$ are polynomials in $u$ with continuous coefficients on $X^n$, so that the invariants $I_m$ satisfy the assumptions of Theorem \ref{mainth} and Corollary \ref{corollary_imp}. The proof is complete. 
\end{proof}

Propositions \ref{nondegKP-2} and \ref{motioninvKP-2} show that the KP-2 equation satisfies the hypotheses of Corollary \ref{corollary_imp}, except possibly the regularity assumption \textbf{(R)}. We now show that \textbf{(R)} holds at the first two orders, which gives the unconditional part of Theorem \ref{KPmain}.

\begin{prop}\label{R2R3}
    For the KP-2 equation, $R_2=R_3=0$.
\end{prop}
\begin{proof}
    The term $R_2$ is the limit of $p^{(1)}$, which is supported on the three-wave resonance manifolds, because of the factor $\delta(-s\omega(k)+s_1\omega(k_1)+s_2\omega(k_2))$. By Proposition \ref{nondegKP-2}, these manifolds are empty (recall also that $V^{(1,1,1)}=0$, so that the configurations with all equal signs give no contribution), hence $R_2=0$. \\
    The term $R_3$ is the limit of $p^{(2)}$, computed in Section 2.2 and in Appendix A. The inner denominators 
    \[
    \Omega_2=-s_1\omega(k_1)+s_3\omega(k_3)+s_4\omega(k_4), \qquad -s_1k_1+s_3k_3+s_4k_4=0,
    \]
    correspond to three-wave interactions, and therefore never vanish on $X$, again by Proposition \ref{nondegKP-2}. As a consequence, the term $\pi\delta(\Omega_2)$ in Proposition \ref{A1} vanishes identically, and 
    \[
    \mathrm{PV}\frac{1}{\Omega_2}=\frac{1}{\Omega_2}
    \]
    is a smooth function. Therefore, the amplitude $W_3^{2,2}$ is a smooth function on $\Gamma^{2,2}$ (the only resonance manifold of order $3$ which is not empty), while, by the Remark on the products of Dirac deltas (with $N=4$ momenta and $d=2$), the Leray measure on $\Gamma^{2,2}$ is locally finite. Thus \textbf{(R)} holds for $N=3$ and, since $R_2=0$, Theorem \ref{mainth} applies with $N=3$ and, for instance, $f=f_6$. Arguing as in the proof of Corollary \ref{corollary_imp}, we get $R_3=0$.
\end{proof}

\begin{proof}[Proof of Theorem \ref{KPmain}]
    By Proposition \ref{R2R3}, $R_2=R_3=0$. If, moreover, \textbf{(R)} holds, Propositions \ref{nondegKP-2} and \ref{motioninvKP-2} and Corollary \ref{corollary_imp} give $R_N=0$ for all $N$, that is, the nonlinear part of the scattering operator for KP-2 degenerates to zero and, of course, 
    \[
    S=\mathrm{Id}. 
    \]
\end{proof}

\begin{remark}\label{HHKrmk}
    Theorem \ref{KPmain} concerns the classical scattering matrix, that is, a formal power series. It is natural to conjecture that the scattering map constructed by Hadac, Herr and Koch \cite{HHK2009,HHK2010erratum} on a small ball of $\dot{H}^{-1/2,0}(\mathbb{R}^2)$ centered at the origin, which is $L^2(X)$ in canonical variables, is the identity there. In order to turn Theorem \ref{KPmain} into such a statement, the following steps would be needed:
    \begin{enumerate}
        \item [($a$)] the analyticity of the scattering map on a small ball of $\dot{H}^{-1/2,0}(\mathbb{R}^2)$, which should follow from its construction by a contraction argument;
        \item [($b$)] the identification of its Taylor coefficients at the origin with the iterated Duhamel (Born) series, without the adiabatic regularization;
        \item [($c$)] the conservation and the well-definedness of the invariants $I_m$, at least on a dense set of regular data, together with the asymptotic vanishing of their interaction parts;
        \item [($d$)] the regularity assumption \textbf{(R)} at every order.
    \end{enumerate}
\end{remark}

\appendix

\section{Complementary Proofs for KP-2}
To justify Zakharov's claim on interior time integrals, we give the following argument, for the second iteration. We define 
\[
T_\varepsilon(t)=\int_{-\infty}^t e^{-\varepsilon|t_1|-it_1\Omega_1}\int_{-\infty}^{t_1}e^{-\varepsilon|t_2|-it_2\Omega_2}\,dt_2\,dt_1,
\]
and
\[
\widetilde{T}_\varepsilon(t)=\int_{-\infty}^t e^{-\varepsilon|t_1|-it_1\Omega_1}\int_{-\infty}^{t_1}e^{\varepsilon t_2-it_2\Omega_2}\,dt_2\,dt_1.
\]
We have the following statement. 
\begin{prop}\label{A1}
The following facts hold in $\mathscr{S}'(\mathbb{R}^2)$, with variables $(u,v)=(\Omega_2,\Delta)=(\Omega_2,\Omega_1+\Omega_2)$.
    \[
    \lim_{\varepsilon\to 0^+}(\lim_{t\to+\infty}T_{\varepsilon}(t))=\lim_{\varepsilon\to 0^+}(\lim_{t\to+\infty}\widetilde{T}_{\varepsilon}(t))=2\pi\delta(\Delta)(\pi\delta(\Omega_2)+i\,\mathrm{PV}\frac{1}{\Omega_2}),
    \]
    where 
    \[
    \langle\mathrm{PV}\frac{1}{x}|\varphi\rangle=\lim_{r\to 0^+}\int_{|x|\geq r}\frac{\varphi(x)}{x}\,dx, \qquad\varphi\in\mathscr{S}(\mathbb{R}).
    \]
\end{prop}
\begin{remark}
    The product of distributions acts as a tensor product. In particular, the action against $\varphi(\Omega_2,\Delta)\in\mathscr{S}'(\mathbb{R}^2)$ is given by 
    \[
    \langle\lim_{\varepsilon\to 0^+}(\lim_{t\to+\infty}T_{\varepsilon}(t))|\varphi\rangle=2\pi^2\varphi(0,0)+2i\pi\lim_{r\to 0^+}\int_{|\Omega_2|\geq r}\frac{\varphi(\Omega_2,0)}{\Omega_2}\,d\Omega_2.
    \]
\end{remark}
We give a technical lemma that is going to be important in the proof.

\begin{lemma}\label{A2}
    Let $m>0$ be a fixed constant. The following limits hold in $\mathscr{S}'(\mathbb{R})$. 
    \begin{align*}
        \lim_{\varepsilon\to 0^+}\frac{1}{m\varepsilon\pm ix}&=\pi\delta(x)\mp i\,\mathrm{PV}\frac{1}{x}, \\
        \lim_{\varepsilon\to 0^+}\frac{2\varepsilon}{\varepsilon^2+x^2}&=2\pi\delta(x).
        \end{align*}
\end{lemma}
\begin{proof}
    We observe that 
    \[
    \frac{1}{m\varepsilon\pm ix}=\frac{m\varepsilon}{m^2\varepsilon^2+x^2}\mp i\frac{x}{m^2\varepsilon^2+x^2}. 
    \]
    Let $\varphi\in\mathscr{S}(\mathbb{R})$. The real part satisfies 
    \[
    \int_{\mathbb{R}}\frac{m\varepsilon\varphi(x)}{m^{2}\varepsilon^{2}+x^{2}}\,dx
    =\int_{\mathbb{R}}\frac{\varphi(m\varepsilon y)}{1+y^{2}}\,dy
    \to\pi\varphi(0), \qquad\varepsilon\to 0^+,
    \]
    that is, 
    \[
    \lim_{\varepsilon\to 0^+}\langle \frac{m\varepsilon}{m^{2}\varepsilon^{2}+x^{2}}|\varphi\rangle=\pi\langle\delta|\varphi\rangle.
    \]
    As regards the imaginary part, since the kernel is odd, we have 
    \[
    \int_{\mathbb{R}}\frac{x\varphi(x)}{m^2\varepsilon^2+x^2}\,dx=\int_0^{+\infty}\frac{x(\varphi(x)-\varphi(-x))}{m^2\varepsilon^2+x^2}\,dx,
    \]
    and dominated convergence gives exactly the principal value integral in the statement. \\
    The proof of the second limit is identical to that of the real part of the first limit, with $m=1$. 
\end{proof}
\begin{remark}
    We remark that these properties can also be used to deduce that 
    \[
    \lim_{\varepsilon\to0^+}\int_{-\infty}^{+\infty}e^{-\varepsilon|t_1|-it_1\Omega}\,dt_1=2\pi\delta(\Omega).
    \]
\end{remark}
\begin{remark}
    For brevity's sake, we introduce the notation 
    \[
    \frac{1}{\Omega+i0}=\lim_{\varepsilon\to 0^+}\frac{1}{\Omega+i\varepsilon} \qquad\text{ in }\mathscr{S}'(\mathbb{R}),
    \]
    that is, 
    \[
    \langle\frac{1}{\Omega+i0}|\varphi\rangle=\lim_{\varepsilon\to 0^+}\int_{\mathbb{R}}\frac{\varphi(\Omega)}{\Omega+i\varepsilon}\,d\Omega, \qquad\varphi\in\mathscr{S}(\mathbb{R}).
    \]
    By Lemma \ref{A2}, 
    \[
    \frac{i}{\Omega+i0}=\frac{1}{-i(\Omega+i0)}=\pi\delta(\Omega)+i\,\mathrm{PV}\frac{1}{\Omega}.
    \]
    With this notation, we can rewrite the limits in Proposition \ref{A1}, recalling Lemma \ref{A2}, as 
    \[
    \lim_{\varepsilon\to 0^+}(\lim_{t\to+\infty}T_{\varepsilon}(t))=\lim_{\varepsilon\to 0^+}(\lim_{t\to+\infty}\widetilde{T}_{\varepsilon}(t))=2\pi\frac{\delta(\Omega_1+\Omega_2)}{-i(\Omega_2+i0)}.
    \]
    (The product must be intended as a tensor product, as in the statement of Proposition \ref{A1}).
\end{remark}

\begin{lemma}\label{A3}
The following limit holds in $\mathscr{S}'(\mathbb{R})$.
    \[
    \lim_{t\to+\infty}\frac{1-e^{-ivt}}{iv}=\pi\delta(v)-i\,\mathrm{PV}\frac{1}{v}.
    \]
\end{lemma}
\begin{proof}
    We have 
    \[
    \frac{1-e^{-ivt}}{iv}=\int_0^te^{-ivs}\,ds,
    \]
    which converges in $\mathscr{S}'(\mathbb{R})$, as $t\to+\infty$, to the Fourier transform of the Heaviside function, that is, to 
    \[
    \lim_{\varepsilon\to0^+}\int_0^{+\infty}e^{-(\varepsilon+iv)s}\,ds=\lim_{\varepsilon\to 0^+}\frac{1}{\varepsilon+iv},
    \]
    and the conclusion follows from Lemma \ref{A2}.
\end{proof}

We may now turn to the proof of Proposition \ref{A1}. First, we prove that 
\[
\lim_{\varepsilon\to 0^+}(\lim_{t\to+\infty}T_{\varepsilon}(t))=2\pi\delta(\Omega_1+\Omega_2)(\pi\delta(\Omega_2)+i\,\mathrm{PV}\frac{1}{\Omega_2}).
\]
We recall that every limit is intended as tempered distributions. \\
The first step is the calculation of the nested integral. The result can be easily seen to be, for $t\geq 0$, 
\[
T_\varepsilon(t)=\frac{1}{(2\varepsilon-i\Delta)(\varepsilon-i\Omega_2)}+\frac{2\varepsilon(1-e^{-(\varepsilon+i\Omega_1)t})}{(\varepsilon^2+\Omega_2^2)(\varepsilon+i\Omega_1)}-\frac{1-e^{-(2\varepsilon+i\Delta)t}}{(2\varepsilon+i\Delta)(\varepsilon+i\Omega_2)}.
\]
As we can see, at finite time and at finite $\varepsilon$, every expression is well defined and smooth. In the limit, the product of distributions is going to have to be interpreted in a more delicate manner. \\
Now we take the limit for $t\to+\infty$, obtaining easily
\[
\lim_{t\to+\infty} T_\varepsilon(t)=\frac{1}{(2\varepsilon-i\Delta)(\varepsilon-i\Omega_2)}+\frac{2\varepsilon}{(\varepsilon^2+\Omega_2^2)(\varepsilon+i\Omega_1)}-\frac{1}{(2\varepsilon+i\Delta)(\varepsilon+i\Omega_2)}.
\]
Before taking the limit as $\varepsilon\to0^+$, we observe that 
\[
\lim_{t\to+\infty} T_\varepsilon(t)\in\mathscr{S}'(\mathbb{R}^2)
\]
is a distribution in the two variables $\Omega_1$, $\Omega_2$, and each term acts separately on each variable. More precisely, the action against a test Schwartz function $\varphi$ is given by 
\[
\langle\frac{1}{2\varepsilon-i\Delta}\cdot\frac{1}{\varepsilon-i\Omega_2}|\varphi(\Omega_2,\Delta)\rangle=\langle\frac{1}{2\varepsilon-i\Delta}\otimes\frac{1}{\varepsilon-i\Omega_2}|\varphi\rangle,
\]
\[
\langle\frac{2\varepsilon}{\varepsilon^2+\Omega_2^2}\cdot\frac{1}{\varepsilon+i\Omega_1}|\varphi(\Omega_2,\Omega_1)\rangle=\langle\frac{2\varepsilon}{\varepsilon^2+\Omega_2^2}\otimes\frac{1}{\varepsilon+i\Omega_1}|\varphi\rangle,
\]
\[
\langle\frac{1}{2\varepsilon+i\Delta}\cdot\frac{1}{\varepsilon+i\Omega_2}|\varphi(\Omega_2,\Delta)\rangle=\langle\frac{1}{2\varepsilon+i\Delta}\otimes\frac{1}{\varepsilon+i\Omega_2}|\varphi\rangle.
\]
After these considerations, we can write this more precisely in $\mathscr{S}'(\mathbb{R}^2)$ as 
\[
\lim_{t\to+\infty} T_\varepsilon(t)=\frac{1}{2\varepsilon-i\Delta}\otimes\frac{1}{\varepsilon-i\Omega_2}+\frac{2\varepsilon}{\varepsilon^2+\Omega_2^2}\otimes\frac{1}{\varepsilon+i\Omega_1}-\frac{1}{2\varepsilon+i\Delta}\otimes\frac{1}{\varepsilon+i\Omega_2}.
\]
At this point we can use Lemma \ref{A2} to calculate that 
\begin{align*}
    \lim_{\varepsilon\to0^+}(\lim_{t\to+\infty}T_\varepsilon(t))&=(\pi\delta(\Delta)+i\,\mathrm{PV}\frac{1}{\Delta})\otimes(\pi\delta(\Omega_2)+i\,\mathrm{PV}\frac{1}{\Omega_2}) \\
    &\qquad+2\pi\delta(\Omega_2)\otimes(\pi\delta(\Omega_1)-i\,\mathrm{PV}\frac{1}{\Omega_1}) \\
    &\qquad-(\pi\delta(\Delta)-i\,\mathrm{PV}\frac{1}{\Delta})\otimes(\pi\delta(\Omega_2)-i\,\mathrm{PV}\frac{1}{\Omega_2}) \\
    &=2i\pi(\delta(\Delta)\otimes\mathrm{PV}\frac{1}{\Omega_2}+\mathrm{PV}\frac{1}{\Delta}\otimes\delta(\Omega_2)) \\
    &\qquad+2\pi\delta(\Omega_2)\otimes(\pi\delta(\Omega_1)-i\,\mathrm{PV}\frac{1}{\Omega_1}).
\end{align*}
Recalling that $\Omega_1=\Delta-\Omega_2$, and observing that, since the change of variables $(\Omega_2,\Omega_1)\mapsto(\Omega_2,\Delta)$ is linear with unit Jacobian,
\[
\delta(\Omega_2)\otimes\delta(\Omega_1)=\delta(\Omega_2)\otimes\delta(\Delta-\Omega_2)=\delta(\Omega_2)\otimes\delta(\Delta),
\]
and, in the same way,
\[
\delta(\Omega_2)\otimes\mathrm{PV}\frac{1}{\Omega_1}=\delta(\Omega_2)\otimes\mathrm{PV}\frac{1}{\Delta},
\]
so that the terms containing 
\[
\mathrm{PV}\frac{1}{\Delta}\otimes\delta(\Omega_2)
\]
cancel out, we get 
\[
\lim_{\varepsilon\to 0^+}(\lim_{t\to+\infty}T_{\varepsilon}(t))=2\pi\delta(\Delta)\otimes(\pi\delta(\Omega_2)+i\,\mathrm{PV}\frac{1}{\Omega_2}),
\]
which is the conclusion. 
\begin{remark}
    Observe that the tensor product of distributions can be commuted because each distribution acts separately on each variable.
\end{remark}

Now we prove that 
\[
\lim_{\varepsilon\to 0^+}(\lim_{t\to+\infty}\widetilde{T}_{\varepsilon}(t))=2\pi\delta(\Omega_1+\Omega_2)(\pi\delta(\Omega_2)+i\,\mathrm{PV}\frac{1}{\Omega_2}).
\]
First, we calculate explicitly the integrals and we see that 
\[
\widetilde{T}_{\varepsilon}(t)=\frac{1}{(2\varepsilon-i\Delta)(\varepsilon-i\Omega_2)}+\frac{1-e^{-i\Delta t}}{i\Delta(\varepsilon-i\Omega_2)}.
\]
Arguing as above, and using Lemma \ref{A3}, we have 
\[
\lim_{t\to+\infty}\widetilde{T}_{\varepsilon}(t)=\frac{1}{(2\varepsilon-i\Delta)}\otimes\frac{1}{(\varepsilon-i\Omega_2)}+(\pi\delta(\Delta)-i\,\mathrm{PV}\frac{1}{\Delta})\otimes\frac{1}{(\varepsilon-i\Omega_2)}.
\]
Now Lemma \ref{A2} implies 
\begin{align*}
\lim_{\varepsilon\to 0^+}(\lim_{t\to+\infty}\widetilde{T}_{\varepsilon}(t))&=(\pi\delta(\Delta)+i\,\mathrm{PV}\frac{1}{\Delta})\otimes(\pi\delta(\Omega_2)+i\,\mathrm{PV}\frac{1}{\Omega_2}) \\
&\qquad+(\pi\delta(\Delta)-i\,\mathrm{PV}\frac{1}{\Delta})\otimes(\pi\delta(\Omega_2)+i\,\mathrm{PV}\frac{1}{\Omega_2}) \\
&=2\pi\delta(\Delta)\otimes(\pi\delta(\Omega_2)+i\,\mathrm{PV}\frac{1}{\Omega_2}).
\end{align*}
The proof is complete.
\begin{remark}
    In the second iteration, the variables $\Omega_1$, $\Omega_2$ are functions of the momenta, and the distributions above have to be composed with these functions; this is possible where the map $(k_j)\mapsto(\Omega_2,\Delta)$ is a submersion on the support of the momentum deltas. For KP-2 this issue does not arise, since $\Omega_2$ is a three-wave mismatch and never vanishes (see Proposition \ref{R2R3}): the term $\pi\delta(\Omega_2)$ vanishes identically and 
    \[
    \mathrm{PV}\frac{1}{\Omega_2}=\frac{1}{\Omega_2}
    \]
    is a smooth function.
\end{remark}

\end{document}